\documentclass[11pt,a4paper]{amsart}

\usepackage[a4paper,margin=2.8cm]{geometry} 
\usepackage{amsmath,amsthm,amssymb,amsfonts,mathrsfs,mathtools} 
\usepackage[all]{xy}

\usepackage{iftex}
\ifPDFTeX
    \usepackage[T1]{fontenc}
    \usepackage{lmodern}
\else
    \usepackage[no-math]{fontspec}
\fi
\usepackage[unicode,colorlinks=true,linkcolor=blue,citecolor=blue,urlcolor=blue]{hyperref}
\theoremstyle{plain}
\newtheorem{thm}{Theorem}[section]
\newtheorem{cor}[thm]{Corollary}
\newtheorem{lem}[thm]{Lemma}
\newtheorem{prop}[thm]{Proposition}
\theoremstyle{definition}

\newenvironment{pf}{\begin{proof}[Proof]}{\end{proof}}

\let\Re\relax
\let\Im\relax
\DeclareMathOperator{\Re}{Re}
\DeclareMathOperator{\Im}{Im}

\DeclareMathOperator{\ch}{ch}
\DeclareMathOperator{\rank}{rank}

\DeclareMathOperator{\Hom}{Hom}

\DeclareMathOperator{\End}{End}
\DeclareMathOperator{\Ext}{Ext}

\DeclareMathOperator{\Coh}{Coh}
\DeclareMathOperator{\Perf}{Perf}

\DeclareMathOperator{\Stab}{Stab}
\DeclareMathOperator{\Pic}{Pic}
\DeclareMathOperator{\Cl}{Cl}
\DeclareMathOperator{\Sing}{Sing}

\DeclareMathOperator{\Spec}{Spec}
\DeclareMathOperator{\Supp}{Supp}
\DeclareMathOperator{\Cone}{Cone}
\DeclareMathOperator{\id}{id}

\newcommand{\cA}{\mathcal{A}}
\newcommand{\cB}{\mathcal{B}}
\newcommand{\cC}{\mathcal{C}}
\newcommand{\cD}{\mathcal{D}}

\newcommand{\cH}{\mathcal{H}}
\newcommand{\cI}{\mathcal{I}}
\newcommand{\cL}{\mathcal{L}}
\newcommand{\cN}{\mathcal{N}}
\newcommand{\cO}{\mathcal{O}}
\newcommand{\cP}{\mathcal{P}}
\newcommand{\cQ}{\mathcal{Q}}
\newcommand{\cU}{\mathcal{U}}
\newcommand{\cV}{\mathcal{V}}
\newcommand{\CC}{\mathbb{C}}
\newcommand{\PP}{\mathbb{P}}
\newcommand{\QQ}{\mathbb{Q}}
\newcommand{\RR}{\mathbb{R}}
\newcommand{\ZZ}{\mathbb{Z}}

\newcommand{\Knum}{K_{\mathrm{num}}}
\newcommand{\ab}{\mathrm{ab}}

\title[Homotopy realization of hyperplane arrangements]{Homotopy realization of hyperplane arrangements in stability manifolds of projective varieties}

\author[T. Mao]{Tianle Mao}
\address{T. Mao: Kavli Institute for the Physics and Mathematics of the Universe (Kavli IPMU), The University of Tokyo, Kashiwa, Chiba 277-8583, Japan}
\email{maotianleciel@gmail.com}

\author[D. Wu]{Dongjian Wu}
\address{D. Wu: Shanghai Institute for Mathematics and Interdisciplinary Sciences (SIMIS), Shanghai 200433, China \& Research Institute of Intelligent Complex Systems, Fudan University, Shanghai 200433, China}
\email{wdj@simis.cn}

\date{}
\hypersetup{pdftitle={Homotopy realization of hyperplane arrangements in stability manifolds of projective varieties},pdfauthor={Tianle Mao, Dongjian Wu}}

\begin{document}
\begin{abstract}
For every finite essential central hyperplane arrangement, we realize the universal abelian cover of its complement as a retract of a connected component of a linear section of the stability manifold of a smooth projective variety. For rational arrangements, the cover occurs as a retract of an entire connected component. In either case the projective variety can be chosen in every dimension \(d \geqslant 3\) and Kodaira dimension \(3 \leqslant \kappa \leqslant d\). In particular, we obtain smooth
projective varieties whose stability manifolds have connected
components with nontrivial homotopy groups in every positive degree.
\end{abstract}
\maketitle

\section{Introduction}
Bridgeland stability conditions were introduced as a mathematical object of Douglas's notion of \(\Pi\)-stability for D-branes \cite{bridgeland2007stability}. A stability condition consists of a central charge and a slicing, and the central charge gives local coordinates on the stability manifold. We study the topology of these manifolds by realizing the universal abelian covers of hyperplane arrangement complements in the stability manifolds of smooth projective varieties.

\subsection{Background and motivation}
For smooth projective varieties, existence of stability conditions is known in all dimensions \cite{li2026remark}. Determining the homotopy type of the resulting stability manifold remains difficult, even for a single connected component. Contractibility of the stability manifold or of a distinguished component has been established in several cases. The stability manifold of every smooth projective curve is contractible \cite{bridgeland2007stability,okada2006stability,macri2007stability}. In dimension two, the principal component for \(\PP^2\) is contractible \cite{li2017space}, as is the geometric locus for any smooth projective complex surface \cite[Theorem A]{rekuski2024contractibility}. For a projective K3 surface, the restriction of \((Z,\cP)\mapsto Z\) to the distinguished component is a covering of a hyperplane complement in the positive period domain \cite[Theorem~1.1]{bridgeland2008stability}. This component is conjectured to be simply connected \cite[Conjecture~1.2]{bridgeland2008stability} and is known to be contractible in Picard rank one \cite{bayer2017derived}. In dimension three, the stability manifold of an abelian threefold of Néron--Severi rank one is contractible \cite{fu2022stability}. Another example is \(E^3\), where \(E\) is an elliptic curve without complex multiplication. A connected component of its stability manifold is identified with the universal cover of \(\cU^+(3)\), which is a contractible space of complex-valued alternating three forms \cite{haiden2024stability}.

For finite-dimensional algebras, contractibility holds for the stability manifolds of bounded derived categories of derived-discrete and silting-discrete algebras \cite{qiu2018contractible,broomhead2016discrete,pauksztello2018contractibility}. The finite-type criterion of \cite{qiu2018contractible} also yields contractible components for Calabi--Yau categories associated with Dynkin quivers.

The stability manifold of a very general quintic threefold has infinitely many connected components \cite{nordskova2026disconnected}. There are also examples with infinitely many pairwise homeomorphic components, where the homeomorphisms preserve the central charge \cite{ouchi2026disconnectedness}. For a general quintic threefold, geometric stability conditions can lie in distinct components \cite{ouchi2026disconnectedness}. This raises the question of which homotopy types can occur among the components of a stability manifold.

Nontrivial higher homotopy in a stability component was exhibited in \cite{chen2026non}. The proof uses localizations of hyperplane arrangements to detect non-asphericity in certain genus-one strata of quadratic differentials, and then transfers the higher homotopy groups to stability components via covering maps \cite[Proposition~3.1 and Theorem~1.3]{chen2026non}. In subsequent work, the universal cover of a particular arrangement complement is realized as a homotopy retract of connected covers of a genus-one differential stratum with Teichm\"uller marking \cite[Proposition~6.4]{chen2026smith}. The same work uses canonical cyclic covers to show that, for certain marked bordered surfaces, the distinguished stability component of the associated \(3\)-Calabi--Yau category has elements of order two in infinitely many higher homotopy groups \cite[Corollary~8.5]{chen2026smith}.

In the derived categories of smooth projective varieties, we construct arrangements using small resolutions \(X \to Y\) of threefolds with only ordinary double points (ODPs). Each exceptional curve \(C\) determines a hyperplane in the space of numerical central charges through the equation \(Z(\cO_C(-1))=0\).

\subsection{Main results}

Fix integers \(3 \leqslant \kappa \leqslant d\). We consider smooth projective complex \(d\)-folds \(X\) of Kodaira dimension \(\kappa\) and write \(\Stab(X)\) for the stability manifold with respect to \(\Knum(X)\).

Let \(\cA\) be a finite essential central arrangement of \(m\)
hyperplanes in \(\CC^r\). Write \(M(\cA)\) for its complement and
\(M(\cA)^{\ab}\) for the universal abelian cover of \(M(\cA)\).
We call \(\cA\) rational if its defining forms can be chosen over
\(\QQ\) in suitable coordinates.

A \emph{linear section} of \(\Stab(X)\) is the inverse image of a
complex linear subspace under the forgetful map \((Z,\cP)\mapsto Z\).

\begin{thm}[Theorem~\ref{thm:realization}]
\label{thm:main}
    Let \(\cA\) be a finite essential central arrangement of \(m\)
    hyperplanes in \(\CC^r\). For every \(d\geqslant 3\) and
    \(3\leqslant\kappa\leqslant d\), there exists a smooth projective
    \(d\)-fold \(X\) of Kodaira dimension \(\kappa\) such that
    \(M(\cA)^{\ab}\) is a retract of a connected component of a
    linear section of \(\Stab(X)\) of codimension \(m-r\).

    If \(\cA\) is rational, one can choose \(X\) so that
    \(M(\cA)^{\ab}\) is a retract of infinitely many pairwise
    homeomorphic connected components of \(\Stab(X)\) itself.
    The homeomorphisms preserve the central charge, and exactly
    one of these components contains geometric stability conditions.
\end{thm}

Taking products with the cycle arrangements of lengths three and four gives the following consequence.

\begin{cor}[Corollary~\ref{cor:all-degrees}]\label{cor:intro}
    For every \(d \geqslant 3\) and \(3 \leqslant \kappa \leqslant d\), there exists a smooth projective variety \(X\) of dimension \(d\) and Kodaira dimension \(\kappa\) whose stability manifold has a connected component \(\Sigma\) satisfying \(\pi_{i}(\Sigma) \ne 0\) for every \(i \geqslant 1\).
\end{cor}

\subsection{Strategy of proof}

Let $\pi \colon X \to Y$ be a projective small resolution of a projective threefold with ODPs. The hyperplanes on which the central charges of the exceptional objects vanish form the arrangement associated with $\pi$. To construct a family over the exponential cover of its complement, we glue a slicing on the null category of $R\pi_*$ to a slicing on $D^b(Y)$. A uniform mass--Hom estimate then allows us to deform the glued slicings to stability conditions on $X$.

Suppose that $Y$ is finite over an abelian variety. At the parameter where all exceptional objects have phase $1/2$ in the glued slicing, we show that every stable factor of a point sheaf in the deformed condition pushes forward to a nonzero finite-length sheaf. The lengths of these pushforwards add up to one, so the point sheaf is stable. This gives a geometric stability condition in the family. On the component containing this point, the central charges of the exceptional objects remain nonzero and admit continuous logarithms. These logarithms define a map back to the cover, and a positive rescaling of the central charges makes the family a section of this map.

To realize a rational arrangement, we choose Weil divisors on a hypersurface with specified local classes at its ODPs. The degrees of their strict transforms on the exceptional curves give the desired numerical relations, which are preserved by the complete-intersection cuts. The construction also gives two exceptional curves with the same numerical class. By restricting stability conditions to the categories supported on these curves, we show that the two corresponding objects have the same highest phase throughout the component. A composition of spherical twists changes their phases by different amounts, distinguishing the translates of the component as in \cite[Proposition~2.2]{ouchi2026disconnectedness}.

We obtain the required dimension and Kodaira dimension by taking products with curves. The family lifts to the product, and restriction to a fiber recovers the threefold retraction. Finally, the defining forms of an arbitrary essential central arrangement embed its complement as a linear section of the complement of a coordinate arrangement. Restricting the retraction and its section to the corresponding loci thus gives the realization for the original arrangement.

\subsection{Contents}
In Section~\ref{sec:preliminaries}, we review stability conditions and give the criteria for recovering and deforming slicings, we also generalize the Bridgeland deformation theorem to fit into our situation. In Section~\ref{sec:slicings}, we prove the mass--Hom estimate and construct the retraction for a small resolution. In Section~\ref{sec:three}, we realize numerical configurations of exceptional curves and distinguish components by spherical twists. In Section~\ref{sec:product}, we construct continuous lifts to products with curves. In Section~\ref{sec:linear}, we prove Theorem~\ref{thm:main} and deduce Corollary~\ref{cor:intro} by considering two cycle arrangements. Appendix~\ref{app:topology} contains the homotopy calculations used in Section~\ref{sec:linear} and some further examples.

\subsection{Notation}

Let \(X\) be a Noetherian scheme. We denote by \(D(\cO_X)\) the unbounded derived category of \(\cO_X\)-modules and by
\[
D_{\Coh}(\cO_X)=\{E \in D(\cO_X) \mid \cH^i(E) \in \Coh(X),\ \forall i \in \ZZ\}
\]
its full triangulated subcategory of objects with coherent cohomology.

For any \(a \in \ZZ\), we define the full subcategories
\begin{align*}
	D^{\leqslant a}(\cO_X)&=\{E \in D(\cO_X) \mid \cH^i(E)=0,\ \forall i>a\};\\
	D^{\geqslant a}(\cO_X)&=\{E \in D(\cO_X) \mid \cH^i(E)=0,\ \forall i<a\}.
\end{align*}
The pair \((D^{\leqslant a}(\cO_X),D^{\geqslant a}(\cO_X))\) is a \(t\)-structure on \(D(\cO_X)\), and hence both subcategories are closed under extensions. For any \(p,q \in \ZZ\) with \(p \leqslant q\), we set
\[
D^{[p,q]}(\cO_X)=D^{\geqslant p}(\cO_X) \cap D^{\leqslant q}(\cO_X).
\]
Sometimes, we also write \(D^{[-\infty,a]}(\cO_X)\) and \(D^{[a,+\infty]}(\cO_X)\) for \(D^{\leqslant a}(\cO_X)\) and \(D^{\geqslant a}(\cO_X)\), respectively. Furthermore, we set
\begin{align*}
	D^{-}(\cO_X)&=\bigcup_{a \in \ZZ}D^{\leqslant a}(\cO_X);\\
	D^{+}(\cO_X)&=\bigcup_{a \in \ZZ}D^{\geqslant a}(\cO_X);\\
	D^{b}(\cO_X)&=D^{+}(\cO_X) \cap D^{-}(\cO_X).
\end{align*}
These are the full subcategories of objects whose cohomology is bounded above, bounded below and bounded, respectively. For any \(* \in \{\leqslant a,\geqslant a,[p,q],-,+,b\}\), we set
\[
D^{*}_{\Coh}(\cO_X)=D_{\Coh}(\cO_X) \cap D^{*}(\cO_X).
\]
By \cite[Tag 0FDB]{stacks-project}, we have equivalences of triangulated categories
\begin{align*}
	D^{-}(X)\coloneqq D^{-}(\Coh(X))&\simeq D^{-}_{\Coh}(\cO_X);\\
	D^{b}(X)\coloneqq D^{b}(\Coh(X))&\simeq D^{b}_{\Coh}(\cO_X).
\end{align*}
We identify these categories via the above equivalences throughout this paper.

\subsection*{Acknowledgements}
We thank Tzu-Yang Chou, Jiahao Hu, Anya Nordskova, Yu Qiu, Nantao Zhang and Yukinobu Toda for helpful discussions and comments during the preparation of this paper. T.M. was supported by World Premier International Research Center Initiative (WPI), MEXT, Japan. D.W. is grateful to Yu-Wei Fan for support. 

\subsection*{AI disclosure}

Inspired by the use of localizations of hyperplane arrangements to detect nontrivial higher homotopy in \cite{chen2026non}, we initially focused on constructing noncontractible components of stability manifolds in dimension three. We worked with projective small resolutions of threefolds with ODPs, where the numerical classes of the exceptional curves define hyperplane arrangements. The idea was to use the universal abelian covers of suitable arrangement complements to establish noncontractibility. Through a series of discussions with GPT-6.2 Astra, we realized the above idea and extended the threefold construction to higher dimensions by taking products with elliptic curves, which gives examples in every dimension at least three. We further showed that, for any essential rational central hyperplane arrangement, the universal abelian cover of its complement can be realized as a retract of a connected component of some stability manifold.

We also used GPT-6.2 Astra to help revise the wording and check the proofs. We take full responsibility for the proofs, results, and final text of the paper.

\section{Preliminaries}\label{sec:preliminaries}
In this section, we recall the notions on Bridgeland stability conditions following \cite{bridgeland2007stability}. In addition, we also give criteria for recovering a slicing from a family of bounded \(t\)-structures and for deforming a slicing by a central charge, which will be used in later sections.

\subsection{Bridgeland stability conditions}
Let \(\cD\) be a triangulated category. A \emph{slicing} on \(\cD\) is a family \(\cP=(\cP(\phi))_{\phi\in\RR}\) of full additive subcategories satisfying the following conditions \cite[Definition~3.3]{bridgeland2007stability}.
\begin{enumerate}
    \item For every \(\phi\in\RR\), we have \(\cP(\phi+1)=\cP(\phi)[1]\).
    \item If \(\phi_1>\phi_2\), then \(\Hom(A_1,A_2)=0\) for \(A_i\in\cP(\phi_i)\).
    \item Every nonzero object $E\in\cD$ admits a finite sequence of distinguished
  triangles 
    \[0 =
\xymatrix @C=5mm{
 E_0 \ar[rr]   &&  E_1 \ar[dl] \ar[rr] && E_2 \ar[dl]
 \ar[r] & \dots  \ar[r] & E_{m-1} \ar[rr] && E_m \ar[dl] \\
& A_1 \ar@{-->}[ul] && A_2 \ar@{-->}[ul] &&&& A_m \ar@{-->}[ul]
}
= E\]
    whose successive cones are nonzero objects $A_j\in\cP(\phi_j)$ with $\phi_1>\cdots>\phi_m$. 
\end{enumerate}
We refer to condition~(2) as \emph{phase orthogonality}. The sequence in (3) is called the \emph{Harder--Narasimhan filtration} \emph{(HN filtration)} of \(E\). We call \(A_j\) its \emph{HN factors} and the \(\phi_j\) its \emph{HN phases}. We write \(\phi^+_{\cP}(E)=\phi_1\) and \(\phi^-_{\cP}(E)=\phi_m\) for the highest and lowest phases.

For an interval \(I\subseteq\RR\), write \(\cP(I)\) for the extension closure of the slices of phases in \(I\). Equivalently, it consists of zero and the objects whose HN phases lie in \(I\). We write \(\cP(>c)=\cP(c,+\infty)\) and \(\cP(\leqslant c)=\cP((-\infty,c])\), with analogous notation for other inequalities. The phase truncation at \(c\) gives a triangle \(E_{>c}\to E\to E_{\leqslant c}\to E_{>c}[1]\). With our convention the corresponding bounded \(t\)-structure is \((\cP(>c),\cP(\leqslant c+1))\) and its heart is \(\cP((c,c+1])\).

For an open interval \(I\) of length less than one, \(\cP(I)\) is quasi-abelian. Its strict short exact sequences are the sequences induced by distinguished triangles with all three terms in \(\cP(I)\) \cite[Lemma~4.3]{bridgeland2007stability}. A slicing is \emph{locally finite} if, for some \(\varepsilon>0\), every \(\cP(\phi-\varepsilon,\phi+\varepsilon)\) is of finite length for this structure.

Fix a class map \(v\colon K_0(\cD)\twoheadrightarrow\Lambda\) to a lattice of finite rank. A \emph{pre-stability condition} with respect to \(v\) is a pair \(\sigma=(Z,\cP)\) consisting of a slicing and a group homomorphism \(Z\colon\Lambda\to\CC\), called the \emph{central charge}, such that, for every $0\ne E\in\cP(\phi)$, we have
\[
    Z(E)\coloneq Z(v(E))\in\RR_{>0}e^{i\pi\phi}.
\]
The nonzero objects of \(\cP(\phi)\) are \emph{semistable of phase \(\phi\)}. The slice \(\cP(\phi)\) is abelian for such a pair, and its simple objects are the \emph{stable objects of phase \(\phi\)} \cite[Lemma~5.2]{bridgeland2007stability}. We write \(\phi_\sigma^\pm=\phi_\cP^\pm\). The \emph{mass} of \(E\) is \(m_\sigma(E)=\sum_{j=1}^m |Z(A_j)|\), where the \(A_j\) are its HN factors, and \(m_\sigma(0)=0\).

Fix a norm on \(\Lambda_\RR=\Lambda\otimes_\ZZ\RR\). A pre-stability condition satisfies the \emph{support property} if there is \(C>0\) such that, for every semistable object $E$, we have
\(\|v(E)\|\leqslant C|Z(E)|. \) We call a pre-stability condition satisfying the support property a \emph{stability condition}, and write \(\Stab_\Lambda(\cD)\) for the space of such conditions with respect to \(v\).

For slicings \(\cP,\cQ\), their distance is given by 
\[
    d(\cP,\cQ)\coloneq\sup_{0\ne E\in\cD}\max_{\epsilon\in\{+,-\}}
    \bigl|\phi^\epsilon_\cP(E)-\phi^\epsilon_\cQ(E)\bigr|.
\]
Furthermore, for stability conditions \(\sigma=(Z,\cP)\) and \(\tau=(W,\cQ)\), their distance is defined by
\[
    d_{\mathrm B}(\sigma,\tau)\coloneq
    \max\left\{d(\cP,\cQ),        \sup_{0\ne E\in\cD}\left|\log\frac{m_\sigma(E)}{m_\tau(E)}\right|\right\}.
\]

\begin{thm}[{\cite{bridgeland2007stability,bayer2019short}}]
\label{thm:deformationb}
With the topology induced by the slicing distance and the usual
topology on $\Hom_{\mathbb Z}(\Lambda,\mathbb C)$, the forgetful map
$(Z,\mathcal P)\mapsto Z$ is a local homeomorphism.
\end{thm}

 Denote by $\Knum(X)$ the numerical Grothendieck group of $D^b(X)$. For a projective variety $X$, we write $\Stab_{\mathrm{num}}(X)$,
or simply $\Stab(X)$, for the space of stability conditions on
$D^b(X)$ with respect to the numerical class map
$K_0(X)\to\Knum(X)$. Given a quotient lattice
$\Knum(X)\twoheadrightarrow\Gamma$, we write $\Stab_\Gamma(X)$
for the space of stability conditions with respect to the composite
$K_0(X)\to\Knum(X)\twoheadrightarrow\Gamma$. A stability condition is called \emph{geometric} if all skyscraper sheaves at closed points are stable of the same phase. It is \emph{rational} if its central charge takes values in \(\QQ+i\QQ\). The right \(\CC\)-action on a stability condition $\sigma=(Z,\cP)$ is defined by 
\[
    (Z,\cP)\cdot w\coloneq\bigl(e^{-i\pi w}Z,\cP(\,\cdot+\Re w)\bigr).
\]
The left action of an exact autoequivalence \(\Phi\) acting on $\sigma$ is given by
\[
    \Phi\cdot(Z,\cP)\coloneq\bigl(Z\circ\Phi_*^{-1},\Phi(\cP)\bigr),
    \qquad \Phi(\cP)(\phi)=\Phi(\cP(\phi)).
\]

Here we introduce a useful lemma to recover the slicing from a family of bounded \(t\)-structures.
\begin{lem}\label{lem:slicing-tstructures}
    Let \(\cD\) be a triangulated category. Suppose that there is a a bounded \(t\)-structure \((\cD_c^{\leqslant 0},\cD_c^{\geqslant 0})\) on \(\cD\) for each \(c \in \RR\). And they satisfied:
    \begin{enumerate}
        \item For any \(c<b\), we have \(\cD_{b}^{\leqslant 0} \subseteq \cD_{c}^{\leqslant 0}\).
        \item For any \(c \in \RR\), we have \(\cD_{c+1}^{\leqslant 0}=\cD_{c}^{\leqslant 0}[1]\).
        \item For any \(c \in \RR\), we have
        \[
            \cD_{c}^{\leqslant 0}=\bigcup_{b>c}\cD_{b}^{\leqslant 0}.
        \]
        \item For any \(E \in \cD\), the set \(\{\tau_{c}^{\leqslant 0}E \mid c \in \RR\}\) is finite up to isomorphism.
    \end{enumerate}
    Then there is a unique slicing \(\cP\) on \(\cD\) such that, for any \(c \in \RR\),
    \[
        \cD_c^{\leqslant 0}=\cP(c,+\infty),\cD_c^{\geqslant 0}=\cP((-\infty,c+1]).
    \]
    More precisely, it is given by
    \[
        \cP(\phi)=\cD_\phi^{\geqslant 1}\cap\bigcap_{c<\phi}\cD_c^{\leqslant 0}
    \]for any \(\phi \in \RR\).
\end{lem}

\begin{pf}
    By (1) and (2), we have \(\cP(\phi+1)=\cP(\phi)[1]\). If \(\phi_{1}>\phi_{2}\), and take \(E_{1} \in \cP(\phi_{1})\) and \(E_{2} \in \cP(\phi_{2})\). By definition, \(E_{1} \in \cD^{\leqslant 0}_{\phi_{2}}\) and \(E_{2} \in \cD^{\geqslant 1}_{\phi_{2}}\), thus \(\Hom_{\cD}(E_{1},E_{2})=0\).
    
    Finally, fix \(0 \neq E \in \cD\) and consider the truncation triangles
    \[
        \tau_{c}^{\leqslant 0}E \to E \to \tau_c^{\geqslant 1}E \to (\tau_c^{\leqslant 0}E)[1]
    \] for any \(c \in \RR\). If \(c<b\), the truncation morphisms induce a canonical morphism \(\phi_{b,c} \colon \tau_{b}^{\leqslant 0}E \to \tau_{c}^{\leqslant 0}E\) over \(E\). By the octahedral axiom, we have \(\Cone(\phi_{b,c}) \in \cD_{b}^{\geqslant 1} \cap \cD_{c}^{\leqslant 0}\). In particular, if \(\tau_{c}^{\leqslant 0}E \in \cD_{b}^{\leqslant 0}\), then \(\Cone(\phi_{b,c}) = 0\), and hence \(\phi_{b,c}\) is an isomorphism.
    
    For any \(c \in \RR\), let 
    \[
	    I_{c} \coloneqq \{c\} \cup \{b \in \RR \mid b>c \text{ and } \phi_{b,c} \text{ is an isomorphism}, \text{ or } b<c \text{ and } \phi_{c,b} \text{ is an isomorphism}\}.
    \]In particular, any two such sets are either disjoint or equal. We claim that \(I_{c} \subset \RR\) is an interval of the form \([\alpha,\beta)\) for some \(-\infty \leqslant \alpha<\beta \leqslant +\infty\). Suppose that \(c<a<b\) and \(\phi_{b,c}\) is an isomorphism. Then \(\tau_{c}^{\leqslant 0}E \in \cD_{b}^{\leqslant 0} \subseteq \cD_{a}^{\leqslant 0}\). Hence \(\phi_{a,c}\) is also an isomorphism, and so is \(\phi_{b,a}\) since \(\phi_{b,c}=\phi_{a,c} \circ \phi_{b,a}\). Thus \(I_{c}\) is an interval. Moreover, by (3), for any \(a \in \RR\), there exists \(b>a\) such that \(\tau_{a}^{\leqslant 0}E \in \cD_{b}^{\leqslant 0}\). Hence \([a,b] \subseteq I_{a}\). Let \(\alpha \coloneqq \inf I_{c}\) and \(\beta \coloneqq \sup I_{c}\). Clearly, if \(\beta<+\infty\), then \(\beta \notin I_{c}\). Otherwise, we have \([\beta,b] \subseteq I_{\beta}=I_{c}\) for some \(b>\beta\), contradicting \(\beta=\sup I_{c}\). Suppose that \(\alpha>-\infty\). Since \([\alpha,b] \subseteq I_{\alpha}\) for some \(b>\alpha\), we have \(I_{\alpha} \cap I_{c} \neq \varnothing\). It follows that \(I_{\alpha}=I_{c}\), and hence \(\alpha \in I_{c}\). This proves the claim.
    
  	By (4), \(\RR\) is a disjoint union of finitely many such intervals.Moreover, by (2) and the boundedness of the \(t\)-structures, we have \(\tau_{c}^{\leqslant 0}E \cong E\) for \(c \ll 0\) and \(\tau_{c}^{\leqslant 0}E = 0\) for \(c \gg 0\). Let \(\phi_{1}>\cdots>\phi_{n}\) be the finite suprema of these intervals. Thus
	\[
  		\RR = [\phi_{1},+\infty) \sqcup \bigsqcup_{i=2}^{n}[\phi_{i},\phi_{i-1}) \sqcup (-\infty,\phi_{n}).
	\]Set \(E_{n}=E\). For \(i=n,\ldots,1\), consider successively the truncation triangles
	\[
  		E_{i-1} \coloneqq \tau_{\phi_{i}}^{\leqslant 0}E_{i} \to E_{i} \to A_{i} \coloneqq \tau_{\phi_{i}}^{\geqslant 1}E_{i} \to E_{i-1}[1]
	\]with respect to the t-structure \((\cD_{\phi_{i}}^{\leqslant 0},\cD_{\phi_{i}}^{\geqslant 0})\). Under these identifications, the morphism \(E_{i-1} \to E_{i}\) is precisely \(\phi_{\phi_{i},\phi_{i+1}}\) for \(i \in \{1,\ldots,n-1\}\). In particular, \(E_{0}=0\) and \(A_{i} \neq 0\) for any \(i \in \{1,\ldots,n\}\).
  
	We claim that \(A_{i} \in \cP(\phi_{i})\). By construction, \(A_{i} \in \cD_{\phi_{i}}^{\geqslant 1}\).On the other hand, setting \(\phi_{n+1} \coloneqq -\infty\), we have \(E_{i} \cong \tau_{c}^{\leqslant 0}E\) for any \(c \in \RR\) with \(\phi_{i+1} \leqslant c <\phi_{i}\). It follows from (1) that \(E_{i-1},E_{i} \in \cD_{c}^{\leqslant 0}\) for any \(c<\phi_{i}\). Since \(\cD_{c}^{\leqslant 0}\) is closed under extensions and the shift \([1]\), we obtain
	\[
  		A_{i} \in \cD_{\phi_{i}}^{\geqslant 1} \cap \bigcap_{c < \phi_{i}}\cD_{c}^{\leqslant 0}=\cP(\phi_{i}).
	\]Therefore, the sequence
	\[
  		0=E_{0} \to E_{1} \to \cdots \to E_{n-1} \to E_{n}=E
  	\]gives the desired Harder--Narasimhan filtration of \(E\).
  	
  	Finally, the above construction shows that \(E \in \cD_{c}^{\leqslant 0}\) if and only if \(\phi_{n}>c\). Thus
  	\[
		\cD_{c}^{\leqslant 0}=\cP(c,+\infty),\cD_{c}^{\geqslant 0}=\cP((-\infty,c+1]).
	\]The uniqueness of the slicing follows immediately from the description of \(\cP(\phi)\).
\end{pf}

We will also use the following form of the deformation argument.

\begin{thm}\label{thm:angular}
    Let \(\cD\) be a triangulated category with a slicing \(\cP\). Let \(v \colon K_0(\cD) \to \Lambda\) be a group homomorphism to a lattice of finite rank. Suppose that for any open interval \(I\) of length less than one, the strict subobjects of every object of \(\cP(I)\) have only finitely many classes in \(\Lambda\). Fix \(0<\eta<1/32\). Let \(W \colon \Lambda \to \CC\) be a homomorphism. Suppose that every nonzero \(E \in \cP(\phi)\) satisfies
    \[
        W(v(E)) \in \{re^{i\pi\psi} \mid r>0, |\psi-\phi|<\eta\}.
    \]Then there is a unique locally finite slicing \(\cQ\) such that \((W,\cQ)\) is a pre-stability condition and \(d(\cP,\cQ)\leqslant\eta\).
\end{thm}

\begin{pf}
	Let \(I=(a,b)\) be an open interval of length less than \(1-2\eta\). By considering the Harder--Narasimhan filtration of any non-zero \(E \in \cP(I)\), we have \(W(v(E)) \in \RR_{>0}e^{i\pi\psi(E)}\) for some \(\phi_{\cP}^{-}(E)-\eta < \psi(E) < \phi_{\cP}^{+}(E)+\eta\). In particular, \(v(E) \neq 0\). Hence distinct terms in a chain of strict subobjects of \(E\) have distinct classes in \(\Lambda\). By assumption, \(\cP(I)\) is of finite length. The assertion now follows from the same argument as in the proof of \cite[Theorem~7.1]{bridgeland2007stability}.
\end{pf}

\section{Stability conditions on a small resolution}\label{sec:slicings}

In this section, we study stability conditions on projective small resolutions of threefolds with ordinary double points. By gluing slicings and deforming central charges, we construct continuous families of stability conditions. When the singular threefold admits a finite morphism to an abelian variety, we further show that a connected component of the stability manifold admits a retraction onto a covering space determined by the numerical classes of the exceptional curves.

Let \(\mathbf{k}\) be an algebraically closed field of characteristic zero, let \(Y\) be a projective threefold over \(\mathbf{k}\) with only ordinary double points (ODPs), and let \(\pi \colon X \to Y\) be a projective small resolution. We now recall the following standard facts:
\begin{itemize}
	\item \(Y\) is a local complete intersection over \(\mathbf{k}\). In particular, \(Y\) is Gorenstein and hence Cohen--Macaulay.
	\item \(Y\) is normal, and \(\Sing(Y)\) consists of finitely many closed points.
	\item \(Y\) has rational singularities, i.e. \(R\pi_*\cO_X \cong \cO_Y\).
	\item The morphism \(\pi\) is crepant, i.e. \(\omega_X \cong \pi^*\omega_Y\).
	\item For any \(y \in \Sing(Y)\), we have
	\[
	\widehat{\cO}_{Y,y} \cong \mathbf{k}[[x_1,x_2,x_3,x_4]]/(x_1x_2-x_3x_4).
	\]
	There are precisely two projective small resolutions of \(\Spec \widehat{\cO}_{Y,y}\) up to isomorphism over \(\Spec \widehat{\cO}_{Y,y}\), and the base change
	\[
	X \times_Y \Spec \widehat{\cO}_{Y,y} \to \Spec \widehat{\cO}_{Y,y}
	\]
	is isomorphic to one of them.
	\item For any \(y \in \Sing(Y)\), the exceptional fiber \(C_y=\pi^{-1}(y)\) is isomorphic to \(\PP^1_{\mathbf{k}}\). Moreover, the inclusion \(C_y \hookrightarrow X\) is a regular closed immersion of codimension two with
	\[
	\cN_{C_y/X} \cong \cO_{C_y}(-1) \oplus \cO_{C_y}(-1).
	\]
	\item Since \(\pi\) is proper with fibers of dimension at most one, for any \(F \in \Coh(X)\), we have \(R^j\pi_*F \in \Coh(Y)\) for every \(j \geqslant 0\) and \(R^j\pi_*F=0\) for every \(j \geqslant 2\) by \cite[Tags 02O5 and 02V7]{stacks-project}. Thus, for any \(E \in D_{\Coh}(\cO_X)\) and \(l \in \ZZ\), we have a natural short exact sequence
	\begin{equation}\label{eq:relative}
		0 \to R^1\pi_*\cH^{l-1}(E) \to \cH^l(R\pi_*E) \to \pi_*\cH^l(E) \to 0.
	\end{equation}
	For objects with cohomology bounded below, this follows from the spectral sequence
	\[
	R^j\pi_*\cH^l(E) \to \cH^{j+l}(R\pi_*E).
	\]
	For arbitrary \(E\), the natural morphism \(E\to\tau^{\geqslant a}E\) induces an isomorphism on the \(l\)-th cohomology sheaves of the derived direct images for all sufficiently small \(a\), by \cite[Tag 08D5]{stacks-project}. Thus the bounded below calculation gives \eqref{eq:relative} in general. In particular, \(R\pi_*\) preserves coherent cohomology, and for any \(p,q \in \ZZ\), we have
	\begin{align*}
		R\pi_*(D^{\geqslant p}_{\Coh}(\cO_X))&\subseteq D^{\geqslant p}_{\Coh}(\cO_Y);\\
		R\pi_*(D^{\leqslant q}_{\Coh}(\cO_X))&\subseteq D^{\leqslant q+1}_{\Coh}(\cO_Y).
	\end{align*}
\end{itemize}

Suppose that \(\Sing(Y)=\{y_1,\ldots,y_m\}\). For each \(i \in \{1,\ldots,m\}\), we set \(C_i=\pi^{-1}(y_i)\), denote by \(\iota_i \colon C_i \hookrightarrow X\) the inclusion and set \(S_i=(\iota_i)_*\cO_{C_i}(-1)\). We define
\begin{align*}
	\cC&=\{F \in \Coh(X) \mid R\pi_*F=0\};\\
	\cN&=\{E \in D^b(X) \mid R\pi_*E=0\}.
\end{align*}
By \eqref{eq:relative}, an object \(E\in D^b(X)\) belongs to \(\cN\) if and only if \(\cH^l(E)\in\cC\) for all \(l\in\ZZ\). In particular, \(\cN\) is closed under the standard truncation functors on \(D^b(X)\). Hence the standard \(t\)-structure on \(D^b(X)\) restricts to a bounded \(t\)-structure on \(\cN\) with heart \(\cC\). Since \(\pi\) is an isomorphism away from the exceptional curves, every object of \(\cN\) has cohomology supported on their union. Moreover, since the exceptional curves are pairwise disjoint, every object of \(\cN\) is a direct sum of objects supported on the individual curves.

\begin{lem}\label{lem:null}
	The following statements hold:
	\begin{itemize}
		\item For each \(i\), the object \(S_i\) is \(3\)-spherical.
		\item For each \(i\), every sheaf in \(\cC\) supported on \(C_i\) is a finite direct sum of copies of \(S_i\).
		\item For each \(i\), every object of \(\cN\) supported on \(C_i\) is an iterated extension of shifts of \(S_i\).
		\item For any integers \(p \leqslant q\), there are only finitely many isomorphism classes of indecomposable objects in \(\cN \cap D^{[p,q]}_{\Coh}(\cO_X)\).
	\end{itemize}
\end{lem}
\begin{pf}
	For each \(i\), the full subcategory of \(\cC\) consisting of sheaves supported on \(C_i\) is of finite length with a unique simple object \(S_i\) up to isomorphism by \cite[Proposition~7.12 and Theorem~7.13]{bodzenta2020categorifying}. Since \(C_i \hookrightarrow X\) is a regular closed immersion, we have a spectral sequence
	\[
	H^j(C_i,\bigwedge^l\cN_{C_i/X}) \to \Ext_X^{j+l}(S_i,S_i).
	\]
	By the description of \(\cN_{C_i/X}\), the only nonzero terms are copies of \(\mathbf{k}\) at \((j,l)=(0,0)\) and \((1,2)\). Hence
	\[
	\Ext_X^j(S_i,S_i) \cong
	\begin{cases}
		\mathbf{k}, & j=0,3,\\
		0, & \text{otherwise}.
	\end{cases}
	\]
	Since \(\omega_X \cong \pi^*\omega_Y\), we have \(S_i \otimes \omega_X \cong S_i\). Thus \(S_i\) is \(3\)-spherical by Serre duality. Since \(\Ext_X^1(S_i,S_i)=0\), every sheaf in \(\cC\) supported on \(C_i\) is a finite direct sum of copies of \(S_i\). The assertion on objects of \(\cN\) then follows from their standard truncation filtrations.
	
	By \cite{keller2008hall}, the full triangulated subcategory of \(\cN\) consisting of objects supported on \(C_i\) is equivalent to \(D_{\mathrm{fd}}(\mathbf{k}[t])\), where \(\mathbf{k}[t]\) is regarded as a dg algebra with \(\deg t=-2\) and zero differential, and \(S_i\) corresponds to \(\mathbf{k}[t]/(t)\). This equivalence is \(t\)-exact with respect to the standard \(t\)-structures, since their hearts consist of finite direct sums of \(S_i\) and \(\mathbf{k}[t]/(t)\), respectively. By the classification of indecomposable objects in \cite{keller2008hall}, every indecomposable object of \(D_{\mathrm{fd}}(\mathbf{k}[t])\) is isomorphic to \((\mathbf{k}[t]/(t^n))[j]\) for some \(n \geqslant 1\) and \(j \in \ZZ\). Its lowest and highest nonzero cohomological degrees are \(-j-2(n-1)\) and \(-j\), respectively. If these degrees belong to \([p,q]\), then
	\[
	p \leqslant -j-2(n-1) \leqslant -j \leqslant q.
	\]
	Hence there are only finitely many possible pairs \((n,j)\). Since the exceptional curves are finite in number and pairwise disjoint, the assertion follows.
\end{pf}

Fix an arbitrary slicing \(\cP_Y\) on \(D^b(Y)\). For \(\theta=(\theta_1,\ldots,\theta_m)\in\RR^m\), give \(S_i\) phase \(\theta_i\) in \(\cN\). Define \(\cP_{\cN,\theta}(\phi)\) to consist of the finite direct sums of the \(S_i[j]\) with \(\theta_i+j=\phi\). This forms a slicing on \(\cN\). Indeed, phase orthogonality follows from the Ext groups and the disjointness of the curves, and the standard cohomology filtrations on the summands supported on the individual curves give its HN filtrations after ordering their factors by phase. Since \(\pi\) has fibers of dimension at most one and
\(R\pi_*\cO_X\simeq\cO_Y\), the functor \(R\pi_*\) induces an
equivalence \(D^b(X)/\cN\simeq D^b(Y)\)
\cite[Theorem~2.14 in the arXiv version]{bondal2018perverse}.

\begin{prop}\label{prop:glue}
    For every \(\theta\in\RR^m\), there is a unique slicing \(\cP_\theta\) on \(D^b(X)\) restricting to \(\cP_{\cN,\theta}\) on \(\cN\) and satisfying \(R\pi_*(\cP_\theta(\phi))\subseteq\cP_Y(\phi)\) for every \(\phi\in\RR\). Its slices are given by
    \begin{equation}\label{eq:glued-slices}
        \cP_\theta(\phi)=(R\pi_*)^{-1}(\cP_Y(\phi))\cap\cP_{\cN,\theta}(>\phi)^\perp\cap{}^\perp\cP_{\cN,\theta}(<\phi).
    \end{equation}
    For \(\theta,\theta'\in\RR^m\), we have
    \[
        d(\cP_\theta,\cP_{\theta'})=\|\theta-\theta'\|_\infty.
    \]
    Moreover, if \(I\) is an open interval of length less than one and \(\cP_Y(I)\) is of finite length for its strict exact structure, then so is \(\cP_\theta(I)\).
\end{prop}

\begin{pf}
    For each \(c\in\RR\), the heart \(\cP_{\cN,\theta}((c,c+1])\) is semisimple, with one simple object \(S_i[j]\) for each \(i\), determined by \(c<\theta_i+j\leqslant c+1\). Since \(X\) is smooth and projective, \(D^b(X)\) is proper. By \cite[Theorems~3.12 and 3.9]{chou2026stability}, the bounded \(t\)-structures on \(\cN\) and \(D^b(Y)\) with hearts \(\cP_{\cN,\theta}((c,c+1])\) and \(\cP_Y((c,c+1])\), respectively, lift to a bounded \(t\)-structure on \(D^b(X)\). Its two truncation subcategories are
    \begin{align*}
        \cD_c^{\leqslant 0}&=(R\pi_*)^{-1}(\cP_Y(>c))\cap{}^\perp\cP_{\cN,\theta}(\leqslant c),\\
        \cD_c^{\geqslant 1}&=(R\pi_*)^{-1}(\cP_Y(\leqslant c))\cap\cP_{\cN,\theta}(>c)^\perp.
    \end{align*}
    These formulas immediately give conditions (1) and (2) of Lemma~\ref{lem:slicing-tstructures}. For \(E\in\cD_c^{\leqslant 0}\), choose \(b>c\) sufficiently close to \(c\) that \((c,b]\) contains neither a HN phase of \(R\pi_*E\) nor any \(\theta_i+j\) with \(j\in\ZZ\). Then \(E\in\cD_b^{\leqslant 0}\), which proves (3).

    For a fixed object \(E\), consider the truncation triangle at \(c\). If \((c,b]\) contains neither a HN phase of \(R\pi_*E\) nor a phase \(\theta_i+j\), its two truncation terms still satisfy the corresponding conditions at \(b\): the image triangle is the quotient phase truncation, and the two kernel phase subcategories in the displayed formulas are unchanged. Hence the truncation triangles agree. Boundedness and shift compatibility make the high-phase truncation equal to \(E\) for \(c\ll0\) and to zero for \(c\gg0\). On the intervening bounded interval there are only finitely many possible jumps, giving (4). Lemma~\ref{lem:slicing-tstructures} therefore yields the desired slicing. The lifted \(t\)-structures restrict and descend to the prescribed \(t\)-structures, so the slicing restricts and descends to the prescribed slicings. Uniqueness and \eqref{eq:glued-slices} follow from \cite[Proposition~3.2 and Corollary~3.3]{broomhead2022partial}.

    By the two truncation descriptions, for every nonzero \(E\) we have
    \begin{align*}
        \phi^-_{\cP_\theta}(E)&=\min\bigl(\{\phi^-_{\cP_Y}(R\pi_*E)\}\cup\{\theta_i+j\mid\Hom_X(E,S_i[j])\ne0\}\bigr),\\
        \phi^+_{\cP_\theta}(E)&=\max\bigl(\{\phi^+_{\cP_Y}(R\pi_*E)\}\cup\{\theta_i+j\mid\Hom_X(S_i[j],E)\ne0\}\bigr),
    \end{align*}
    where a zero direct image contributes no phase. The indices of the nonzero Hom spaces are independent of \(\theta\), so each extreme changes by at most \(\|\theta-\theta'\|_\infty\). Evaluating on the \(S_i\) gives equality (with both sides zero when \(m=0\)).

    Finally, \(\cP_{\cN,\theta}(I)\) is semisimple for an open interval \(I\) of length less than one. Since the direct image preserves strict exact sequences in the interval categories, the proof of \cite[Lemma~3.4]{broomhead2022partial} applies whenever \(\cP_Y(I)\) is of finite length, and yields the last assertion.
\end{pf}

We now specialize to the slicing of a rational geometric stability condition. Fix such a condition \(\sigma_Y=(Z_Y,\cP_Y)\) on \(D^b(Y)\), normalized by \(Z_Y(\cO_y)=-1\) and \(\cO_y\in\cP_Y(1)\) for every closed point \(y\). We use an induced stability condition of \cite[Theorem~6.2]{li2026stability}. It admits a mass--Hom bound by \cite[Theorem~7.5]{li2026stability}, and has the full numerical support property by \cite[Theorem~2.1]{cheng2026remark}. In particular, for each \(G\in\Perf(Y)\) there is a constant \(b_G>0\) such that
\begin{equation}\label{eq:ybound}
    \dim_\mathbf{k}\Hom_Y(G,F)\leqslant b_Gm_Y(F)\quad\text{for every }F\in D^b(Y).
\end{equation}
Here \(m_Y(F)\) denotes the mass of \(F\), the sum of the absolute charges of its HN factors. We define \(Z_0(E)=Z_Y(R\pi_*E)\). It factors through \(\Knum(X)\), since \(\chi(G,R\pi_*E)=\chi(L\pi^*G,E)\) for every \(G\in\Perf(Y)\).

For any open interval \(I=(a,b)\) with \(b-a<1\), the support property on \(Y\) gives a positive lower bound for the absolute charges of nonzero semistable objects, since their numerical classes are nonzero lattice points. Projecting the charges onto the middle ray of \(I\) gives a positive lower bound for the projected charge of every nonzero object of \(\cP_Y(I)\). Additivity bounds the lengths of strict filtrations. Thus \(\cP_Y(I)\), and hence \(\cP_\theta(I)\) by Proposition~\ref{prop:glue}, is of finite length. Moreover, if \(A_1,\ldots,A_s\) are the HN factors of \(E\) for \(\cP_\theta\), their nonzero direct images are precisely the HN factors of \(R\pi_*E\) for \(\cP_Y\). Consequently,
\[
    \sum_{j=1}^s|Z_0(A_j)|=m_Y(R\pi_*E).
\]
We next establish a uniform estimate on the size of the reduced objects in a bounded range of phases.

Let \(\cN_{\mathrm{red}}\) be the full subcategory of \(D^b(X)\) consisting of objects having no nonzero direct summand in \(\cN\). For \(G,F\in D^b(X)\), we set
\[
    h(G,F)=\sum_{l\in\ZZ}\dim_\mathbf{k}\Hom_X(G,F[l]).
\]

\begin{prop}\label{prop:mass}
    Fix a bounded set \(\Theta\subset\RR^m\) and a bounded interval \(I\subset\RR\). For every fixed \(G\in D^b(X)\), there is a constant \(C_G>0\) such that, for any \(\theta\in\Theta\) and \(E\in\cP_\theta(I)\cap\cN_{\mathrm{red}}\), we have
    \[
        h(G,E)\leqslant C_Gm_Y(R\pi_*E).
    \]
    In particular, there is a constant \(C>0\) such that, for any \(\theta\in\Theta\) and \(E\in\cP_\theta(I)\cap\cN_{\mathrm{red}}\), we have
    \[
        \|[E]\|\leqslant Cm_Y(R\pi_*E).
    \]
\end{prop}

\begin{pf}
    \textbf{Step 1.} We claim that there are integers \(p<q-2\) such that, for any \(\theta\in\Theta\) and \(E\in\cP_\theta(I)\), we have
    \[
        E\in D^{[p+1,q-1]}_{\Coh}(\cO_X),\qquad R\pi_*E\in D^{[p+1,q]}_{\Coh}(\cO_Y).
    \]
    We may assume \(\Theta\ne\varnothing\). Fix \(\theta_0\in\Theta\) and take \(\rho>\operatorname{diam}_{\|\cdot\|_\infty}(\Theta)\). By Proposition~\ref{prop:glue}, we have
    \[
        d(\cP_\theta,\cP_{\theta_0})\leqslant\|\theta-\theta_0\|_\infty<\rho.
    \]
    Hence \(\cP_\theta(\phi)\subseteq\cP_{\theta_0}((\phi-\rho,\phi+\rho))\). Since \(I\) is bounded, there is a bounded interval \(I'\subset\RR\), independent of \(\theta\), such that \(\cP_\theta(I)\subseteq\cP_{\theta_0}(I')\) for all \(\theta\in\Theta\).

    Since \(X\) is smooth and projective, any two bounded \(t\)-structures on \(D^b(X)=\Perf(X)\) are equivalent in the sense of \cite[Remark~5.4]{neeman2024bounded}. In particular, there is a positive integer \(u\) such that
    \[
        \cP_{\theta_0}((0,1])\subseteq D^{[-u,u]}_{\Coh}(\cO_X).
    \]
    As \(I'\) is bounded, finitely many shifts of this heart generate an extension-closed subcategory containing \(\cP_{\theta_0}(I')\). Thus we may choose fixed integers \(p<q-2\) such that \(\cP_\theta(I)\subseteq D^{[p+1,q-1]}_{\Coh}(\cO_X)\) for every \(\theta\in\Theta\). By \eqref{eq:relative}, we obtain \(R\pi_*E\in D^{[p+1,q]}_{\Coh}(\cO_Y)\), as required.

    \textbf{Step 2.} We show that there exists a distinguished triangle in \(D^b(X)\)
    \begin{equation}\label{eq:mass-triangle}
        B\to E\to C\xrightarrow{\delta}B[1],
    \end{equation}
    where \(B\in D^{[p,q]}_{\Coh}(\cO_X)\) and \(C\in\cN\cap D^{[p-1,q]}_{\Coh}(\cO_X)\).

    Let \(\varepsilon_E\colon L\pi^*R\pi_*E\to E\) be the counit of the adjunction. In \(D^-_{\Coh}(\cO_X)\), consider the truncation triangle
    \[
        A\to L\pi^*R\pi_*E\to B\to A[1],
    \]
    where \(A=\tau^{\leqslant p-1}L\pi^*R\pi_*E\) and \(B=\tau^{\geqslant p}L\pi^*R\pi_*E\). Since \(L\pi^*\) is right \(t\)-exact, we have \(A\in D^{\leqslant p-1}_{\Coh}(\cO_X)\) and \(B\in D^{[p,q]}_{\Coh}(\cO_X)\). As \(E\in D^{\geqslant p+1}_{\Coh}(\cO_X)\), both \(\Hom_X(A,E)\) and \(\Hom_X(A[1],E)\) vanish. Hence \(\varepsilon_E\) factors uniquely through a morphism \(B\to E\). Taking its cone gives \eqref{eq:mass-triangle}, with \(C\in D^{[p-1,q]}_{\Coh}(\cO_X)\) by extension closure.

    Since \(\cO_Y\simeq R\pi_*\cO_X\), the projection formula gives
    \[
        R\pi_*E\xrightarrow{\ \sim\ }R\pi_*L\pi^*R\pi_*E.
    \]
    By adjunction, the inverse is \(R\pi_*\varepsilon_E\). Applying \(R\pi_*\) to the truncation triangle, we obtain a distinguished triangle
    \[
        R\pi_*A\to R\pi_*E\to R\pi_*B\to (R\pi_*A)[1].
    \]
    By \eqref{eq:relative}, \(R\pi_*A\in D^{\leqslant p}(\cO_Y)\), whereas \(R\pi_*E\in D^{\geqslant p+1}(\cO_Y)\). Thus the first morphism is zero and the triangle splits, which implies
    \[
        R\pi_*B\cong R\pi_*E\oplus (R\pi_*A)[1].
    \]
    On the other hand, \(R\pi_*B\in D^{\geqslant p}(\cO_Y)\) and \((R\pi_*A)[1]\in D^{\leqslant p-1}(\cO_Y)\). The inclusion of the latter summand is therefore zero, so \(R\pi_*A=0\). It follows that the natural map \(R\pi_*E\to R\pi_*B\) is an isomorphism. Since the composite with the direct image of \(B\to E\) is the identity of \(R\pi_*E\), we obtain \(R\pi_*C=0\), as desired. Moreover, \eqref{eq:relative} implies that \(\cH^l(A)\in\cC\) for all \(l\in\ZZ\).

    \textbf{Step 3.} For every fixed \(G\in D^b(X)\), we prove that there is a constant \(C'_G>0\), independent of \(\theta\) and \(E\), such that
    \(
        h(G,B)\leqslant C'_Gm_Y(R\pi_*E).
    \)
    Take a very ample line bundle \(\cL\) on \(X\). First consider \(G=\cL^{\otimes(-r)}\) for \(r\geqslant1\). Write \(\cL|_{C_i}\cong\cO_{C_i}(d_i)\), where \(d_i>0\). Then for all \(l\ne0\),
    \[
        H^l(X,S_i\otimes\cL^{\otimes r})\cong H^l(\PP^1,\cO_{\PP^1}(-1+rd_i))=0.
    \]
    By Lemma~\ref{lem:null} and Step~2, the same vanishing holds for every \(\cH^t(A)\otimes\cL^{\otimes r}\). The convergent spectral sequence \cite[Tag 0G9Q]{stacks-project}
    \[
        H^s(X,\cH^t(A)\otimes\cL^{\otimes r})\to H^{s+t}(X,A\otimes\cL^{\otimes r})
    \]
    has only the column \(s=0\). Since \(A\in D^{\leqslant p-1}_{\Coh}(\cO_X)\), we obtain \(R\Gamma(X,A\otimes\cL^{\otimes r})\in D^{\leqslant p-1}(\mathbf{k})\). Applying \(R\Gamma(X,-\otimes\cL^{\otimes r})\) to the truncation triangle in Step~2, and using the projection formula, we have for every \(l\geqslant p\)
    \begin{align*}
        \Hom_X(\cL^{\otimes(-r)},B[l])&\cong H^l(X,B\otimes\cL^{\otimes r})\\
        &\cong H^l(X,L\pi^*R\pi_*E\otimes\cL^{\otimes r})\\
        &\cong H^l(Y,R\pi_*E\otimes^L R\pi_*\cL^{\otimes r}).
    \end{align*}
    Since \(B\in D^{[p,q]}_{\Coh}(\cO_X)\) and \(\dim X=3\), the Hom space on the left vanishes outside \(p\leqslant l\leqslant q+3\).

    The object \(R\pi_*\cL^{\otimes r}\) need not be perfect. However, since \(Y\) is projective and Noetherian, for any \(c\in\ZZ\) there is a distinguished triangle
    \[
        P\to R\pi_*\cL^{\otimes r}\to Q\to P[1]
    \]
    in \(D^b(Y)\) with \(P\in\Perf(Y)\) and \(Q\in D^{\leqslant c}_{\Coh}(\cO_Y)\), by approximation by perfect complexes \cite[Tags 08E8 and 08ES]{stacks-project}. Choose \(c\) such that \(c+q+3<p-1\). Right \(t\)-exactness of the derived tensor product and the upper bound on \(R\pi_*E\) imply
    \[
        Q\otimes^L R\pi_*E\in D^{\leqslant c+q}_{\Coh}(\cO_Y).
    \]
    By Grothendieck vanishing, we have \(R\Gamma(Y,Q\otimes^L R\pi_*E)\in D^{\leqslant c+q+3}(\mathbf{k})\). Therefore, for \(p\leqslant l\leqslant q+3\), we have
    \begin{align*}
        H^l(Y,R\pi_*E\otimes^L R\pi_*\cL^{\otimes r})&\cong H^l(Y,R\pi_*E\otimes^L P)\\
        &\cong\Hom_Y(P^\vee[-l],R\pi_*E).
    \end{align*}
    The choice of \(P\) depends only on \(\cL,r,p,q\), and not on \(\theta\) or \(E\). As \(P^\vee[-l]\) is perfect, \eqref{eq:ybound} gives the bound for each of the finitely many Hom spaces. Summing over \(l\) yields
    \[
        h(\cL^{\otimes(-r)},B)\leqslant C'_{\cL^{\otimes(-r)}}m_Y(R\pi_*E).
    \]
    The desired estimate is preserved under shifts, finite direct sums, cones and direct summands in \(G\), by additivity and the long exact Hom sequences. Since \(\cL^{\otimes(-1)},\ldots,\cL^{\otimes(-4)}\) generate \(D^b(X)=\Perf(X)\) as a triangulated category closed under direct summands by \cite[Theorem~4]{orlov2009remarks}, the estimate holds for any fixed \(G\in D^b(X)\).

    \textbf{Step 4.} We now assume that \(E\in\cN_{\mathrm{red}}\) and prove the first inequality of the proposition. In \eqref{eq:mass-triangle}, we have \(C\in\cN\cap D^{[p-1,q]}_{\Coh}(\cO_X)\). By Lemma~\ref{lem:null}, the indecomposable objects in this subcategory have finitely many isomorphism classes, with representatives \(V_1,\ldots,V_s\), independent of \(\theta\) and \(E\). By the Krull--Schmidt property of \(D^b(X)\), we can write
    \[
        C\cong\bigoplus_{\nu=1}^s V_\nu^{\oplus r_\nu},\qquad\text{ for } r_\nu\in\ZZ_{\geqslant0}.
    \]
    For each \(\nu\), the \(r_\nu\) components of \(\delta\) in \(\Hom_X(V_\nu,B[1])\) are \(\mathbf{k}\)-linearly independent. Otherwise a linear dependence allows a change of basis in \(V_\nu^{\oplus r_\nu}\) making one component zero. We would then have a decomposition \(C\cong V_\nu\oplus C_0\) with \(\delta=(0,\delta_0)\), giving
    \[
        E\cong\Cone(\delta)[-1]\cong V_\nu\oplus\Cone(\delta_0)[-1].
    \]
    This contradicts \(E\in\cN_{\mathrm{red}}\), since \(V_\nu\) is a nonzero object of \(\cN\).

    Thus, by Step~3,
    \[
        r_\nu\leqslant\dim_\mathbf{k}\Hom_X(V_\nu,B[1])\leqslant h(V_\nu,B)\leqslant C'_{V_\nu}m_Y(R\pi_*E).
    \]
    For any fixed \(G\in D^b(X)\), we obtain
    \[
        h(G,C)=\sum_{\nu=1}^s r_\nu h(G,V_\nu)\leqslant\left(\sum_{\nu=1}^s C'_{V_\nu}h(G,V_\nu)\right)m_Y(R\pi_*E).
    \]
    Applying \(\Hom_X(G,-)\) to \eqref{eq:mass-triangle} and summing over all shifts, we conclude that
    \[
        h(G,E)\leqslant h(G,B)+h(G,C)\leqslant\left(C'_G+\sum_{\nu=1}^s C'_{V_\nu}h(G,V_\nu)\right)m_Y(R\pi_*E).
    \]

    \textbf{Step 5.} Finally, choose finitely many objects \(G_1,\ldots,G_t\in D^b(X)\) such that the functionals \(\chi(G_j,-)\) span the dual of the finite-dimensional real vector space \(\Knum(X)_\RR\). By equivalence of norms, there is \(M>0\) such that, for every \(v\in\Knum(X)_\RR\),
    \[
        \|v\|\leqslant M\sum_{j=1}^t|\chi(G_j,v)|.
    \]
    Applying Step~4, we obtain
    \begin{align*}
        \|[E]\|&\leqslant M\sum_{j=1}^t|\chi(G_j,E)|\leqslant M\sum_{j=1}^t h(G_j,E)\\
        &\leqslant M\left(\sum_{j=1}^t C_{G_j}\right)m_Y(R\pi_*E).
    \end{align*}
    This proves the proposition.
\end{pf}

In general, the restriction to \(\cN_{\mathrm{red}}\) cannot be removed when \(m>0\). Indeed, for any \(i\), the objects \(S_i^{\oplus n}\) have zero direct image, while their numerical classes have unbounded norm, since \(\chi(\cL^{-1},S_i)=d_i>0\) by the calculation in Step~3. In particular, the estimate applies to every indecomposable object with nonzero direct image.

\begin{cor}\label{cor:sector}
    Fix a bounded set \(\Theta\subset\RR^m\) and \(0<\delta<1/8\). There is a constant \(K_{\Theta,\delta}>0\) such that, for any \(\theta\in\Theta\), \(\phi\in\RR\) and \(E\in\cP_\theta((\phi-\delta,\phi+\delta))\cap\cN_{\mathrm{red}}\), we have
    \begin{equation}\label{eq:sector}
        \|[E]\|\leqslant K_{\Theta,\delta}|Z_0(E)|.
    \end{equation}
\end{cor}

\begin{pf}
    Shifting \(E\) if necessary, we may assume \(0\leqslant\phi<1\). Apply Proposition~\ref{prop:mass} with \(I=(-\delta,1+\delta)\). Since \(R\pi_*E\in\cP_Y((\phi-\delta,\phi+\delta))\), projecting the central charges of its HN factors onto \(e^{i\pi\phi}\RR\) gives
    \[
        |Z_0(E)|\geqslant\cos(\pi\delta)m_Y(R\pi_*E).
    \]
    The result follows, since the norms of numerical classes and the absolute charges are invariant under shifts.
\end{pf}

\begin{lem}\label{lem:finiteclass}
    Fix \(\theta\) and an open interval \(I=(a,b)\) of length less than one. The strict subobjects and the strict quotients of a fixed \(E\in\cP_\theta(I)\) have only finitely many numerical classes.
\end{lem}

\begin{pf}
    Write a strict subobject as \(A=A_0\oplus A_{\mathrm{red}}\) with \(A_0\in\cN\) and \(A_{\mathrm{red}}\in\cN_{\mathrm{red}}\). Both summands lie in the interval category. Set \(t=(a+b)/2\). Projection onto the ray of phase \(t\), first for \(R\pi_*A\) and then for \(R\pi_*(E/A)\), gives
    \[
        \cos(\pi(b-a)/2)m_Y(R\pi_*A)\leqslant\Re(e^{-i\pi t}Z_0(A))\leqslant\Re(e^{-i\pi t}Z_0(E)).
    \]
    Hence Proposition~\ref{prop:mass}, applied with \(\Theta=\{\theta\}\) and the given interval \(I\), bounds \(\|[A_{\mathrm{red}}]\|\). The summand \(A_0\) is a sum of the finitely many \(S_i[j]\) of phases in \(I\). Since it embeds strictly in \(E\), their multiplicities are bounded by \(\dim_\mathbf{k}\Hom_X(S_i[j],E)\). Thus \([A]\) ranges over a bounded subset of the lattice \(\Knum(X)\). The quotient has class \([E]-[A]\).
\end{pf}

Fix \(0<\delta<1/8\) and \(0<\eta<\min\{\delta,1/32\}\). The perturbation will be chosen separately on the null objects. On the remaining indecomposable objects, the estimate of Corollary~\ref{cor:sector} controls its size.

\begin{thm}\label{thm:perturb}
    Let \(\Theta\subset\RR^m\) be bounded and let \(\theta\in\Theta\). Suppose that \(T\in\Hom(\Knum(X),\CC)\) satisfies
    \[
        K_{\Theta,\delta}\|T\|_{\mathrm{op}}<\sin(\pi\eta),\qquad T([S_i])\in\RR_{>0}e^{i\pi\theta_i}\quad(1\leqslant i\leqslant m).
    \]
    There is a unique numerical stability condition \((Z_0+T,\cQ)\) with \(d(\cP_\theta,\cQ)\leqslant\eta\). Each \(S_i\) is stable of phase \(\theta_i\).
\end{thm}

\begin{pf}
    Set \(W=Z_0+T\). For an indecomposable \(E\in\cP_\theta(\phi)\) with \(R\pi_*E\ne0\), \eqref{eq:sector} gives \(|T([E])|<\sin(\pi\eta)|Z_0(E)|\). The open disk of this radius about \(Z_0(E)\) is contained in the sector of phases \((\phi-\eta,\phi+\eta)\). An indecomposable \(E\in\cN\cap\cP_\theta(\phi)\) is a shift of some \(S_i\), and its charge is on the ray of phase \(\phi\). Taking direct sums preserves the sector. The finite length property established after Proposition~\ref{prop:glue}, together with Lemma~\ref{lem:finiteclass} and Theorem~\ref{thm:angular}, now gives \(\cQ\).

    For a \(\cQ\)-semistable indecomposable \(E\) of phase \(\psi\), its old phases lie in \((\psi-\delta,\psi+\delta)\). If \(R\pi_*E\ne0\), we obtain
    \[
        |W(E)|\geqslant(1-K_{\Theta,\delta}\|T\|_{\mathrm{op}})|Z_0(E)|\geqslant\frac{1-K_{\Theta,\delta}\|T\|_{\mathrm{op}}}{K_{\Theta,\delta}}\|[E]\|.
    \]
    If \(R\pi_*E=0\), the old interval has length less than one, so \(E=S_i[j]\). In that case \(\|[E]\|/|W(E)|=\|[S_i]\|/|T([S_i])|\). In the decomposition of a semistable object all summands have the same phase, so these finitely many bounds and the preceding inequality give the support property.

    In a sufficiently short interval around \(\theta_i\), a strict sequence with middle term \(S_i\) has both ends in \(\cN\). Indeed its image is a strict sequence with zero middle term in the quotient interval. The kernel in this interval is semisimple and \(S_i\) is simple there. The short-interval construction of Theorem~\ref{thm:angular} thus gives stability, and the lifted phase of \(T([S_i])\) is \(\theta_i\).
\end{pf}

For \(G\in D^b(X)\) and a closed point \(x\in X\), Riemann--Roch gives
\begin{equation}\label{eq:euler}
    \chi(G,S_i)=-c_1(G)\cdot C_i,\qquad \chi(G,\cO_x)=\rank G.
\end{equation}
Thus \([\cO_x]\) is independent of \(x\). Each \([S_i]\) is nonzero, since an ample divisor has positive degree on \(C_i\). The class \([\cO_x]\) lies outside the span of \([S_1],\ldots,[S_m]\), as one sees by taking \(G=\cO_X\). The numerical relations among the \(C_i\) are exactly those among the \([S_i]\).

Let \(V_\pi=\operatorname{span}_{\RR}\{[S_1],\ldots,[S_m]\}\) and assume \(m>0\). Write
\[
    U_\pi=\{z\in\Hom_{\RR}(V_\pi,\CC)\mid z([S_i])\ne0 \text{ for all }i\}.
\]
Take an ample integral divisor \(H\) on \(X\) and let \(z^0([S_i])=\sqrt{-1}(H\cdot C_i)\). This defines a functional by \eqref{eq:euler}. Let \(\widehat U_\pi\) be the connected component of
\[
    \{(z,w)\in U_\pi\times\CC^m\mid e^{w_i}=z([S_i])\text{ for all }i\}
\]
through \(u^0=(z^0,w^0)\), where \(w_i^0=\log(H\cdot C_i)+i\pi/2\). Write \(\rho\) for its projection to \(U_\pi\). The choice of component matters when several of the classes are proportional. Each \(\theta_i(u)=\Im(w_i)/\pi\) gives a continuous choice of phase. Choose a rational projection \(\Knum(X)_{\RR}\to V_\pi\) which sends \([\cO_x]\) to zero, possible by \eqref{eq:euler}, and extend \(z\) by this projection to a functional \(\widehat z\) on \(\Knum(X)_{\RR}\).

\begin{prop}\label{prop:family}
    There is a continuous positive function \(\lambda\) on \(\widehat U_\pi\), with \(\lambda(u^0)\in\QQ\), and a continuous map
    \[
        g\colon\widehat U_\pi\to\Stab(X),\qquad g(u)=(Z_0+\lambda(u)\widehat{\rho(u)},\cQ_u)
    \]
    such that \(d(\cQ_u,\cP_{\theta(u)})\leqslant\eta\). We have \(Z_{g(u)}(\cO_x)=-1\) for every closed point \(x\), and \(S_i\) is stable of phase \(\theta_i(u)\).
\end{prop}

\begin{pf}
    Around each \(u\) choose a neighborhood on which \(\theta\) and \(\|\widehat{\rho(-)}\|_{\mathrm{op}}\) are bounded. On it, by Corollary~\ref{cor:sector}, there is a common bound for the ratios \(\|[E]\|/|Z_0(E)|\) over nonzero reduced objects in all the relevant short intervals. Thus a sufficiently small positive constant is admissible on the neighborhood. At each point the admissible positive coefficients form an interval starting at zero, using the supremum of the ratios at that point. A locally finite partition of unity gives an admissible continuous coefficient. Multiplying it by a positive constant at most one makes its value at \(u^0\) rational. Apply Theorem~\ref{thm:perturb} with \(T=\lambda(u)\widehat{\rho(u)}\), using the singleton bound at the point if necessary.

    At \(u_*\), there is a local continuous lift of these central charges through \(g(u_*)\) by Theorem~\ref{thm:deformationb}. For \(u\) near \(u_*\), the slicings of \(g(u)\) and \(g(u_*)\) differ by at most \(2\eta+\|\theta(u)-\theta(u_*)\|_\infty\). Hence the slicing of \(g(u)\) is at distance less than one from that of the local lift. They have the same central charge, so they agree by \cite[Lemma~6.4]{bridgeland2007stability}. The normalization follows from \(\widehat z([\cO_x])=0\).
\end{pf}

Suppose in addition that there is a finite morphism \(f_Y\colon Y\to B\) to an abelian variety. Let \(f=f_Y\pi\). For a closed subset \(D\subset X\), write \(\cD_D(X)\) for the full subcategory of objects with cohomology supported on \(D\).

\begin{lem}\label{lem:fiber}
    If \(D\) is a connected component of a reduced fiber of \(f\), each stability condition on \(X\) restricts continuously to \(\cD_D(X)\), with lattice the image in \(\Knum(X)\). A stable object of the restricted condition is stable on \(X\).
\end{lem}

\begin{pf}
    The action of \(f^*\Pic^0(B)\) preserves slicings, and the HN factors of a fiber-supported object are supported on the fiber \cite[Theorem~2.23, Proposition~3.1 and Lemmas~3.3--3.4]{li2026products}. The categories of objects on different connected components of the fiber are mutually orthogonal. Decomposing the filtration in these summands shows that the factors of an object supported on \(D\) are supported on \(D\).

    Let \(E\) be semistable and supported on \(D\). Each \(f^*L\), \(L\in\Pic^0(B)\), is trivial in a neighborhood of \(D\), so tensoring fixes \(E\) and permutes the isomorphism classes of its stable factors. A divisible abelian group acts trivially through a finite group, hence every stable factor is fixed by all these line bundles. The support criterion of \cite{li2026products} forces each such indecomposable object on one connected component of a fiber. The first stable subobject maps nontrivially to \(E\), so its support meets \(D\) and it is supported on \(D\). Induction on the remaining length proves the same for all factors. This gives the assertion on stability. The support bound restricts to the image lattice, and the distance of slicings cannot increase because the extreme phases are preserved.
\end{pf}

\begin{prop}\label{prop:point}
    For every closed point \(x\in X\), the skyscraper sheaf \(\cO_x\)
    is \(g(u^0)\)-stable of phase \(1\). In particular, \(g(u^0)\)
    is geometric.
\end{prop}

\begin{pf}
    Here all \(\theta_i=1/2\). We have \(R\pi_*\cO_x=\cO_{\pi(x)}\in\cP_Y(1)\). For \(j\leqslant0\), \(\Hom_X(\cO_x,S_i[j])=0\), using purity of \(S_i\) when \(j=0\). For \(j\geqslant1\), \(\Hom_X(S_i[j],\cO_x)=0\). Thus \(\cO_x\in\cP_{\theta(u^0)}(1)\) by \eqref{eq:glued-slices}.

    Refine its HN filtration for \(g(u^0)\) into stable factors \(E_1,\ldots,E_N\). Their old phases lie in \([1-2\eta,1+2\eta]\). Lemma~\ref{lem:fiber} and finiteness of \(f_Y\) give zero-dimensional support for the cohomology of \(R\pi_*E_j\). Every finite-length sheaf on \(Y\) has phase one by its composition series. The standard cohomology filtration of a zero-dimensional complex therefore has factors of phases \(1-l\) in cohomological degree \(l\). Only phase one lies in the stated interval, so each \(R\pi_*E_j\) is a sheaf. It is nonzero, since the kernel has only half-integral phases at \(u^0\). Additivity of Euler characteristic gives \(1=\sum_j\operatorname{length}(R\pi_*E_j)\). Thus \(N=1\), and \(Z_{g(u^0)}(\cO_x)=-1\) determines its phase.
\end{pf}

Let \(\Sigma\) be the connected component containing \(g(u^0)\). Choose a closed point \(x\) away from the exceptional curves. The component of the reduced fiber through \(x\) consists of \(x\) alone. The image lattice of \(\cD_{\{x\}}(X)\) is \(\ZZ\cdot[\cO_x]\), so \(Z_\sigma(\cO_x)\ne0\) throughout \(\Sigma\). Stability of \(\cO_x\) is open. At a limit of conditions for which it is stable, it is semistable, and Lemma~\ref{lem:fiber} gives stable factors of classes \(n_j[\cO_x]\). Being on the same ray as \(Z_\sigma(\cO_x)\) forces \(n_j>0\), and \(\sum_jn_j=1\). Its stable locus is therefore also closed. It follows that
\begin{equation}\label{eq:logpoint}
    \log|Z_\sigma(\cO_x)|+i\pi\bigl(\phi_\sigma(\cO_x)-1\bigr)
\end{equation}
is a continuous logarithm of \(-Z_\sigma(\cO_x)\). This fixes the lift of the \(\CC\)-action used to normalize \(\cO_x\) to phase one and \(Z(\cO_x)=-1\).

For the remainder of this section, we work over \(\mathbf{k}=\CC\).
For each \(i\), let \(\Sigma_i^{\mathrm{loc}}\) be the connected
component of the normalized stability manifold of \(\cD_{C_i}(X)\)
containing the chamber whose heart is the category
\(\operatorname{Coh}_{C_i}(X)\) of coherent sheaves on \(X\) supported
on \(C_i\). The map \((Z,\cP)\mapsto Z(S_i)\) from
\(\Sigma_i^{\mathrm{loc}}\) to \(\CC\setminus\ZZ\) is a universal
covering \cite[Theorem~7.3 in the arXiv version]{toda2009stability}.

\begin{lem}\label{lem:toda}
    For each \(i\), the normalized restriction to \(\cD_{C_i}(X)\)
    sends \(\Sigma\) into \(\Sigma_i^{\mathrm{loc}}\).
    Consequently, the function
    \[
        \Sigma\to\CC,\qquad
        \sigma\longmapsto -\frac{Z_\sigma(S_i)}{Z_\sigma(\cO_x)}
    \]
    is nowhere zero and admits a continuous logarithm.
\end{lem}

\begin{pf}
    A coherent sheaf supported on \(C_i\) has a finite filtration
    by powers of the ideal of \(C_i\), with successive quotients
    that are coherent sheaves on \(C_i\). Since \(C_i\simeq\PP^1\),
    the image lattice is generated by \([S_i]\) and \([\cO_x]\)
    for a closed point \(x\in C_i\). These classes are independent
    by \eqref{eq:euler}. Completion along \(C_i\) identifies
    \(\cD_{C_i}(X)\) with the corresponding supported category of
    the standard small resolution. Indeed, the finite thickenings
    agree, and completion preserves Ext between supported coherent
    sheaves. The identification then extends to bounded complexes
    by standard truncation.

    We show that the normalized restriction at the geometric base
    point has heart \(\operatorname{Coh}_{C_i}(X)\). Let \(E\) be a
    stable object in the restricted heart, and let \(p\) and \(q\)
    be its lowest and highest nonzero standard cohomological degrees.
    If \(q>0\), a point quotient of \(\cH^q(E)\) gives a nonzero map
    \(E\to\cO_y[-q]\). Since \(\cO_y[-q]\) has phase \(1-q\leqslant0\),
    this contradicts phase orthogonality.

    If \(p<0\), choose a closed point \(y\in\Supp\cH^p(E)\) and
    let \(e\) be the depth of \(\cH^p(E)_y\). Its support has
    dimension at most one, so \(e\leqslant1\) and
    \(\Ext^e_X(\cO_y,\cH^p(E))\ne0\). In the spectral sequence
    \[
        \Ext^j_X(\cO_y,\cH^l(E))
        \to \Hom_X(\cO_y,E[j+l]),
    \]
    the term at \((e,p)\) survives. Every incoming differential
    starts in negative Ext degree, and every outgoing differential
    ends below cohomological degree \(p\). Hence
    \(\Hom_X(\cO_y,E[p+e])\ne0\). If \(p+e<0\), this contradicts
    phase orthogonality. If \(p+e=0\), the nonzero map forces \(E\)
    to have phase \(1\), and stability of both objects gives
    \(E\simeq\cO_y\), contradicting \(p<0\).

    Thus every stable object in the restricted heart is a coherent
    sheaf. HN and Jordan--H\"older filtrations give
    the same conclusion for every object of the heart. The two
    bounded hearts therefore coincide.

    Let \(Z\) be the central charge at this normalized restriction.
    Since \(\cO_{C_i}(j)\) lies in the heart for every \(j\in\ZZ\),
    the values
    \[
        Z(\cO_{C_i}(j))=Z(S_i)-(j+1)
    \]
    lie in the upper half-plane or on the negative real axis.
    This forces \(\Im Z(S_i)>0\), so the normalized restriction
    at the geometric base point lies in the chamber defining
    \(\Sigma_i^{\mathrm{loc}}\). By continuity and connectedness,
    the normalized restriction sends all of \(\Sigma\) into
    \(\Sigma_i^{\mathrm{loc}}\). The coordinate \(Z(S_i)\) is
    nowhere zero and admits a continuous logarithm on this simply
    connected component. Pulling it back along normalized restriction
    gives the required logarithm of
    \(-Z_\sigma(S_i)/Z_\sigma(\cO_x)\).
\end{pf}

\begin{thm}\label{thm:retract}
    There is a holomorphic submersion \(R\colon\Sigma\to\widehat U_\pi\) with a continuous section \(j\) such that \(\rho R(\sigma)=Z_\sigma|_{V_\pi}\). The point \(j(u^0)\) is rational and geometric.
\end{thm}

\begin{pf}
    Adding the logarithm in \eqref{eq:logpoint} to that of \(-Z_\sigma(S_i)/Z_\sigma(\cO_x)\) in Lemma~\ref{lem:toda} gives a continuous logarithm \(\ell_i\) of \(Z_\sigma(S_i)\) on \(\Sigma\). Define \(j(u)\) by multiplying the central charge of \(g(u)\) by \(1/\lambda(u)\) and keeping its slicing. Positive real rescaling preserves the component and gives \(Z_{j(u)}|_{V_\pi}=\rho(u)\). Since \(H\) is integral, the projection rational, and \(\lambda(u^0)\) rational, Proposition~\ref{prop:point} then gives the assertion about \(j(u^0)\).

    Choose the additive constants of the logarithms by \(\ell_i(j(u^0))=w_i^0\). Then
    \[
        R(\sigma)=\bigl(Z_\sigma|_{V_\pi},(\ell_i(\sigma))_{i=1}^m\bigr)
    \]
    lies in the chosen component \(\widehat U_\pi\). For \(u=(z,w)\), the difference \(\ell_i(j(u))-w_i\) belongs to \(2\pi i\ZZ\), depends continuously on \(u\), and vanishes at \(u^0\). It vanishes everywhere, so \(Rj=\id\). In local central charge coordinates \(\rho R\) is restriction to \(V_\pi\), a surjective complex linear map. Since \(\rho\) is locally biholomorphic, \(R\) is a holomorphic submersion.
\end{pf}

\section{Numerical configurations of exceptional curves}\label{sec:three}
In this section, we construct projective small resolutions of threefolds
with ODPs and prescribed numerical relations among the exceptional
curves. We first explain how to make the singular threefold finite
over an abelian threefold while preserving these relations. We then
use spherical twists to distinguish infinitely many connected
components of the stability manifold. Throughout this section we
work over \(\CC\).

Let \(h\colon Z\to W\) be a projective small resolution of a
projective threefold with ODPs, with \(Z\) smooth and connected.
Let \(B\) be an abelian threefold and let \(A\) and \(M\) be very
ample line bundles on \(B\) and \(W\), respectively. For \(k\geqslant3\),
take three general sections \(s_1,s_2,s_3\) of \(L=A\boxtimes M^{\otimes k}\)
and set
\[
    Y=V(s_1,s_2,s_3)\subset B\times W,\qquad
    X=(\id_B\times h)^{-1}(Y),\qquad N=\int_B c_1(A)^3.
\]
Write \(\pi\colon X\to Y\) for the induced morphism.

\begin{lem}\label{lem:cut}
    The projection \(Y\to B\) is finite and \(\pi\) is a projective
    small resolution with \(X\) smooth and connected. In addition, the following hold.
    \begin{enumerate}
        \item \(Y\) has only ordinary double points, with
        \[
            \Sing(Y)=\bigsqcup_{y\in\Sing(W)}Y_y,\qquad
            Y_y=Y\cap(B\times\{y\}),\qquad \#Y_y=N.
        \]
        \item Restriction induces an isomorphism
        \[
            H^j(B\times Z,\QQ)\xrightarrow{\ \sim\ }H^j(X,\QQ)
            \qquad \text{ for }j\leqslant2.
        \]
        \item For \(k\gg0\), \(K_X\) is nef and big.
    \end{enumerate}
\end{lem}

\begin{pf}
    We first show that the projection to \(B\) is finite. Set
    \(\cV=H^0(W,M^{\otimes k})\) and let \(\Delta\subset\cV^3\)
    consist of triples whose common zero locus has positive dimension.
    For \((u_1,u_2,u_3)\in\Delta\), let \(a\) be the first index
    such that \(\dim V(u_1,\ldots,u_a)>3-a\). Since \(W\) is
    Cohen--Macaulay, the preceding intersection is pure of dimension
    \(4-a\). Hence \(u_a\) vanishes on one of its irreducible
    components \(T\).

    Choose \(s,t\in H^0(W,M)\) with \(s/t\) nonconstant on \(T\).
    The restrictions of \(s^jt^{k-j}\), \(0\leqslant j\leqslant k\),
    to \(T\) are linearly independent. Thus vanishing on \(T\)
    imposes at least \(k+1\) conditions on \(u_a\).
    For fixed \(u_1,\ldots,u_{a-1}\) there are only finitely many
    choices of \(T\). Hence \(\operatorname{codim}_{\cV^3}\Delta\geqslant k+1\).

    Set \(P=H^0(B\times W,L)^3\) and let \(I\subset B\times P\)
    consist of pairs \((b,\mathbf s)\) for which the three sections
    have a positive-dimensional common zero locus on \(\{b\}\times W\).
    Since \(P\to(A_b\otimes\cV)^3\) is surjective for each \(b\), we have
    \[
        \dim I\leqslant\dim P+\dim B-(k+1)<\dim P.
    \]
    Thus for general \(\mathbf s\), the projection \(Y\to B\) is
    proper with finite fibers, hence finite.

    The pullback of \(|L|\) is base point free, so the successive
    inverse images in \(B\times Z\) are smooth by Bertini's theorem.
    For \(y\in\Sing(W)\), the restrictions to \(B\times\{y\}\)
    are three general sections of \(A\), so they meet transversely
    in \(N\) points. At each \((b,y)\in Y_y\), the three equations
    eliminate the local parameters of \(B\). Hence
    \(\widehat{\cO}_{Y,(b,y)}\simeq\widehat{\cO}_{W,y}\), and
    \(\pi\) induces the given small resolution at \(y\).
    Elsewhere \(\pi\) is an isomorphism.

    Let \(X_a\) be the inverse image of the first \(a\) cuts,
    with \(X_0=B\times Z\) and \(X_3=X\). At each step the
    positive-dimensional fibers are curves over a locus of
    codimension three. The induced morphism is therefore semismall.
    By \cite[Proposition~2.1.5]{decataldo2002hard},
    \[
        H^j(X_{a-1},\QQ)\xrightarrow{\ \sim\ }H^j(X_a,\QQ)
        \qquad \text{ for }j<6-a,\quad 1\leqslant a\leqslant3.
    \]
    This proves (2) and gives \(H^0(X,\QQ)=\QQ\).

    Finally, by adjunction, we have
    \[
        \omega_Y\simeq
        \bigl(A^{\otimes3}\boxtimes(\omega_W\otimes M^{\otimes3k})\bigr)|_Y,
        \qquad \omega_X\simeq\pi^*\omega_Y.
    \]
    For \(k\gg0\), \(\omega_Y\) is ample, which proves (3).
\end{pf}

We now record the consequence of (2) in Lemma~\ref{lem:cut} for numerical equivalence.
For \(y\in\Sing(W)\), set \(C_y=h^{-1}(y)\) and
\(C_{y,b}=\{b\}\times C_y\) for \((b,y)\in Y_y\).
By the Lefschetz \((1,1)\) theorem, every rational divisor class on
\(X\) is the restriction of one on \(B\times Z\). Its degree on
\(\{b\}\times C_y\) is independent of \(b\), and every divisor on
\(Z\) pulls back to \(B\times Z\). Thus
\begin{equation}\label{eq:cut-relations}
    \sum_y\sum_{(b,y)\in Y_y}a_{y,b}C_{y,b}\equiv0
    \quad\Longleftrightarrow\quad
    \sum_y\left(\sum_{(b,y)\in Y_y}a_{y,b}\right)C_y\equiv0.
\end{equation}

\begin{samepage}
We next construct Weil divisors with given local classes at several
nodes of a single hypersurface. Fix distinct points
\(p_1,\ldots,p_m\in\PP^4\) and positive integers \(n_{ij}\) for
\(1\leqslant i\leqslant r\) and \(1\leqslant j\leqslant m\).\par\nopagebreak
\begin{lem}\label{lem:surfaces}
    There is a closed subscheme \(D\subset\PP^4\) satisfying the
    following conditions.
    \begin{enumerate}
        \item The codimension-two components of \(D\) are distinct
        integral surfaces \(T_1,\ldots,T_r\), and \(D\) is reduced
        at their generic points.
        \item For \(a\gg0\), a general \(W\in|\cI_D(a)|\) has an
        ordinary double point at each \(p_j\). For every \(j\) there
        is an isomorphism
        \[
            \lambda_j\colon\Cl(\widehat{\cO}_{W,p_j})
            \xrightarrow{\ \sim\ }\ZZ,\qquad
            \lambda_j([T_i]_{p_j})=n_{ij}
            \quad(1\leqslant i\leqslant r).
        \]
    \end{enumerate}
\end{lem}
\end{samepage}

\begin{pf}
    Let \(R\) be the completed local ring of a threefold node.
    The exceptional divisor of
    \(\widetilde U=\operatorname{Bl}_{\mathfrak m}\Spec R\)
    is a quadric \(Q\simeq\PP^1\times\PP^1\) with conormal bundle
    \(\cO_Q(1,1)\). Since \(H^i(Q,\cO_Q(l,l))=0\) for \(i=1,2\)
    and \(l>0\), restriction to \(Q\) induces an isomorphism on
    Picard groups for every infinitesimal thickening. Thus,
    \[
        \Pic(\widetilde U)\simeq\Pic(Q),\qquad
        \Cl(R)\simeq\Pic(Q)/\ZZ(1,1)
        \xrightarrow{\ \sim\ }\ZZ,\quad [(a,b)]\longmapsto a-b.
    \]
    The strict transform of a plane through the node meets \(Q\)
    in a ruling line. We order the rulings so that its class is \(1\).

    Choose general planes \(P_j\) through \(p_j\) avoiding the other
    marked points. In affine coordinates at \(p_j\), take a
    nondegenerate quadratic form \(q_j\) vanishing on \(P_j\).
    Let \(D_j\) be the finite scheme defined by
    \((q_j)+\mathfrak m_{p_j}^3\) at \(p_j\), and take
    \(D_0=\bigcup_j(P_j\cup D_j)\). Since \(q_j\) vanishes on
    \(P_j\), the quadratic terms of the local equations of \(D_0\)
    at \(p_j\) span \(\CC q_j\). By Serre vanishing, for \(a\gg0\)
    these terms can be chosen independently at the marked points.
    Thus a general \(W_0\in|\cI_{D_0}(a)|\) has an ODP at each
    \(p_j\) and is normal by \cite[Theorem~1.1]{brevik2016grothendieck}.
    With the generators chosen above, we have
    \[
        [P_l]_{p_j}=\delta_{lj},\qquad
        F_i=\sum_{l=1}^m n_{il}P_l,\qquad [F_i]_{p_j}=n_{ij}.
    \]

    Let \(H\) be the hyperplane class and \(U=(W_0)_{\mathrm{reg}}\).
    For \(b\gg0\), the sheaf \(\cO_{W_0}(F_i+bH)\) is globally generated.
    On \(U\), the product of the resulting morphism with the
    inclusion \(U\hookrightarrow\PP^4\), followed by the Segre
    embedding, gives an embedding by a subsystem of
    \(|F_i+(b+1)H|\). By Bertini's theorem a general hyperplane
    section of \(U\) is smooth and integral. The closure \(T_i\) of this section
    in \(W_0\) is linearly equivalent to \(F_i+(b+1)H\), since
    \(W_0\setminus U\) has codimension at least two. In particular,
    \([T_i]_{p_j}=n_{ij}\). We may choose the \(T_i\) to be distinct.

    Let \(D\) be the union of the reduced surfaces \(T_i\) and the
    finite schemes \(D_j\). The equation of \(W_0\), multiplied
    by a power of a linear form avoiding the \(p_j\), gives a
    section of \(\cI_D(a)\) with nonzero quadratic term at every
    \(p_j\) for all sufficiently large \(a\). Hence a general
    \(W\in|\cI_D(a)|\) has the same projectivized tangent cone
    \(Q_j=V(q_j)\) at \(p_j\) as \(W_0\).

    In \(\operatorname{Bl}_{p_j}\PP^4\), the strict transforms of
    \(W_0\) and \(W\) are smooth along \(Q_j\). The strict transform
    \(\widetilde T_i\) is the same in both, so its restriction to
    \(Q_j\) is in either case the scheme \(\widetilde T_i\cap Q_j\).
    Hence in \(\Pic(Q_j)/\ZZ(1,1)\) we have
    \[
        [T_i]_{p_j,W}=[\widetilde T_i\cap Q_j]
        =[T_i]_{p_j,W_0}=n_{ij}.\qedhere
    \]
\end{pf}

\begin{thm}\label{thm:integral}
    Let \(L\) be a lattice generated by nonzero vectors
    \(v_1,\ldots,v_m\), with \(m\geqslant1\). Suppose that
    \(\ell(v_j)>0\) for all \(j\) and some \(\ell\in L^\vee_\RR\).
    Then there is a projective small resolution
    \(\pi\colon X_3\to Y\) of a threefold with ODPs finite over an
    abelian threefold, with \(K_{X_3}\) nef and big, and a split
    inclusion \(\iota\colon L\hookrightarrow\Knum(X_3)\) such that
    \[
        \{[\cO_C(-1)]\mid C\text{ exceptional for }\pi\}
        =\{\iota(v_j)\mid 1\leqslant j\leqslant m\}.
    \]
    Each class occurs on at least two disjoint curves. Conversely,
    the exceptional classes of any projective small resolution
    admit a common strictly positive integral functional.
\end{thm}

\begin{pf}
    Since the inequalities \(\ell(v_j)>0\) define a nonempty open
    cone, we may choose a primitive \(\ell_1\in L^\vee\) satisfying
    them. Extend \(\ell_1\) to a basis
    \(\ell_1,\ldots,\ell_r\) of \(L^\vee\). Adding sufficiently large
    positive multiples of \(\ell_1\) to the other basis elements,
    we may assume that \(n_{ij}=\ell_i(v_j)>0\) for all \(i,j\).

    Take \(D,T_i,W\) as in Lemma~\ref{lem:surfaces}. Since \(D\)
    has codimension two and is smooth at the general point of each
    \(T_i\), it follows from \cite[Theorem~1.1]{brevik2016grothendieck}
    that \(W\) is normal and
    \[
        \Cl(W)=\ZZ[H]\oplus\bigoplus_{i=1}^r\ZZ[T_i],
    \]
    where \(H\) is the hyperplane class. The marked nodes are isolated
    in \(\Sing(W)\), so we can resolve the other singularities by a
    projective modification \(f\colon W'\to W\) which is an isomorphism
    near the \(p_j\). The class group of \(W'\) is generated by \(f^*H\),
    the strict transforms \(T_i'\) and the exceptional divisors \(E_l\)
    of \(f\). Only the \(T_i'\) have nonzero local classes at the
    marked nodes.

    At \(p_j\), choose coordinates and a ruling prime \(P\) so that
    \[
        R=\widehat{\cO}_{W',p_j}=\CC[[x,y,z,w]]/(xy-zw),
        \qquad P=(x,z),\qquad
        \widehat{\cO_{W'}(-T_i')}_{p_j}\simeq P^{(n_{ij})}.
    \]
    We claim that \(P^{(n)}=P^n\). Under
    \((x,z,w,y)=(su,sv,tu,tv)\), the monomials of \(R\) are
    \(s^at^bu^cv^d\) with \(a+b=c+d\). Since \((s)\cap R=P\) and
    \(x=su\) has order one, the valuation at \(P\) is the
    restriction of the \(s\)-adic valuation. Thus every monomial
    of a series in \(P^{(n)}\) has \(a\geqslant n\). As
    \(c+d=a+b\geqslant n\), we can choose \(0\leqslant l\leqslant n\)
    with \(l\leqslant c\) and \(n-l\leqslant d\). Then
    \[
        s^at^bu^cv^d=(su)^l(sv)^{n-l}
                    s^{a-n}t^bu^{c-l}v^{d-n+l}\in P^n.
    \]
    Grouping the terms of a series by these \(n+1\) generators
    gives the claim.

    Set \(Z=\operatorname{Bl}_{\cO_{W'}(-T_1')}W'\). The ideal is
    invertible off the nodes. Since blowing up commutes with flat
    base change and taking a positive power does not change the blow-up,
    \[
        Z\times_{W'}\Spec R\simeq
        \operatorname{Bl}_{P^{n_{1j}}}\Spec R
        \simeq\operatorname{Bl}_P\Spec R.
    \]
    This is the small resolution of the node. In particular \(Z\)
    is smooth. Let \(C_j\) be the exceptional curve over \(p_j\)
    and set \(D_i=-\widetilde T_i\) on \(Z\). The tautological
    bundle of \(\operatorname{Bl}_P\Spec R\) has degree one on
    the exceptional line. Thus \(D_i\cdot C_j=n_{ij}\), while the
    remaining generators have degree zero on every \(C_j\).
    Since \(\Pic(Z)\simeq\Cl(W')\), we obtain
    \[
        \sum_j a_j C_j\equiv0
        \quad\Longleftrightarrow\quad
        \sum_j n_{ij}a_j=0\ \text{for all }i
        \quad\Longleftrightarrow\quad
        \sum_j a_jv_j=0.
    \]

    Apply Lemma~\ref{lem:cut} to \(Z\to W'\) with \(k\gg0\).
    The resulting threefold \(X_3\) has \(K_{X_3}\) nef and big,
    and each \(C_j\) has \(\int_B c_1(A)^3=6\chi(A)\geqslant6\)
    disjoint copies \(C_{j,b}\). Denote the pullbacks of \(D_i\)
    to \(X_3\) by \(D_i^X\), and set \(s_{j,b}=[\cO_{C_{j,b}}(-1)]\).
    By \eqref{eq:euler} and \eqref{eq:cut-relations}, the rational
    relations among the \(s_{j,b}\) are exactly those among the
    corresponding \(v_j\), repeated for each \(b\). In the basis
    dual to the \(\ell_i\), consider the integral homomorphism
    \[
        T\colon\Knum(X_3)\to L,\qquad
        v\longmapsto\bigl(-\chi(\cO_{X_3}(D_i^X),v)\bigr)_{i=1}^r.
    \]
    By \eqref{eq:euler}, \(T(s_{j,b})=v_j\). Thus \(T\) maps
    \(L'=\sum_{j,b}\ZZ s_{j,b}\) onto \(L\) and is injective on
    \(L'\otimes\QQ\). Since \(L'\) is torsion free, \(T|_{L'}\)
    is an isomorphism. Its inverse gives the required inclusion
    \(\iota\), with \(T\iota=\id_L\).

    Conversely, any ample integral divisor \(H\) gives the positive
    functional \(-\chi(\cO(H),-)\), since its value on
    \([\cO_C(-1)]\) is \(H\cdot C>0\).
\end{pf}

Let \(\Sigma\subset\Stab(X_3)\) be the component of
Theorem~\ref{thm:retract}. We now use two curves of the same
numerical class to distinguish its translates.

\begin{prop}\label{prop:twist}
    Suppose that \(C_i\ne C_j\) and \([S_i]=[S_j]\) in \(\Knum(X_3)\).
    Then \(\Phi_3=T_{S_i}T_{S_j}^{-1}\) acts trivially on
    \(\Knum(X_3)\), and the components
    \(\Phi_3^k(\Sigma)\), \(k\in\ZZ\), are pairwise distinct.
    Among them only \(\Sigma\) meets the geometric locus.
\end{prop}

\begin{pf}
    As in Lemma~\ref{lem:toda}, completion along the two curves
    identifies \(\cD_{C_i}(X_3)\) with \(\cD_{C_j}(X_3)\), matching
    their usual hearts, \(S_i\) with \(S_j\), and the classes of
    points. Write \(\sigma_i,\sigma_j\) for the two restrictions
    of \(\sigma\) given by Lemma~\ref{lem:fiber}. Their central
    charges agree since \([S_i]=[S_j]\).

    At any geometric stability condition, the proof of Lemma~\ref{lem:toda}
    identifies both hearts after the same normalization with the
    usual heart. Hence \(\sigma_i=\sigma_j\) there, in particular
    at \(g(u^0)\). Along any path from \(g(u^0)\) in \(\Sigma\),
    the two restrictions lift the same path under the forgetful
    map. Uniqueness of path lifts gives
    \[
        \Delta(\sigma)\coloneq\phi^+_\sigma(S_i)-\phi^+_\sigma(S_j)=0
    \]
    for every \(\sigma\in\Sigma\) and every geometric \(\sigma\).

    By Lemma~\ref{lem:null} and disjointness of the curves,
    \(S_i,S_j\) are orthogonal \(3\)-spherical objects. Their
    twists commute and both act on \(\Knum(X_3)\) by
    \(v\mapsto v-\chi(S_i,v)[S_i]\) \cite{seidel2001braid}.
    Thus \((\Phi_3)_*=\id\). Since each twist shifts its spherical
    object by \([-2]\) and fixes the other, we have
    \(\Phi_3^{-k}(S_i)\simeq S_i[2k]\) and
    \(\Phi_3^{-k}(S_j)\simeq S_j[-2k]\). Consequently,
    \[
        \Delta(\Phi_3^k\sigma)=\Delta(\sigma)+4k=4k
        \qquad\text{ for }\sigma\in\Sigma,
    \]
    which distinguishes the components and proves the assertion
    about the geometric locus.
\end{pf}

\section{Products with curves}\label{sec:product}
In this section, we lift continuous families of stability conditions
to products with curves. Restriction to any fiber recovers the
original family. Taking products with elliptic curves and curves
of genus five allows us to vary the dimension and the Kodaira
dimension independently.

Let \(F\) be a smooth projective complex variety and \(D\) a smooth
projective curve. Write \(r\) and \(q_D\) for the projections to
\(F\) and \(D\), respectively, and let \(i_p\colon F\hookrightarrow
F\times D\) be the inclusion of the fiber over \(p\in D\). Set
\[
    \alpha(E)=[Li_p^*E],\qquad \beta(E)=[Rr_*E].
\]
Both maps descend to numerical classes by adjunction for the Euler
pairing, and \(\alpha\) is independent of \(p\).

\begin{lem}\label{lem:lattice}
    Suppose that \(H^1(D,\QQ)\) and \(H^{2j+1}(F,\QQ)(j)\)
    have no common simple Hodge constituent for any \(j\).
    Then \((\alpha,\beta)\) is an isomorphism with inverse given by
    \[
        \begin{aligned}
            \Knum(F)\oplus\Knum(F)&\to\Knum(F\times D),\\
            (u,v)&\longmapsto r^*u+i_{p*}\bigl(v-\chi(\cO_D)u\bigr).
        \end{aligned}
    \]
    For elliptic curves \(D\), this holds outside finitely many
    isogeny classes.
\end{lem}

\begin{pf}
    By the hypothesis, there is no nonzero morphism of rational
    Hodge structures from \(H^1(D,\QQ)\) to
    \(H^{2j+1}(F,\QQ)(j)\) for any \(j\). By polarizability, the
    Künneth component of \(\ch(E)\) involving \(H^1(D,\QQ)\)
    therefore vanishes. Write
    \(\ch(E)=r^*a+r^*b\cdot q_D^*[p]\). Restriction to a fiber
    and Grothendieck--Riemann--Roch yield
    \[
        \ch(Li_p^*E)=a,\qquad
        \ch(Rr_*E)=b+\chi(\cO_D)a.
    \]
    Since \(\Knum(F\times D)\) is torsion free, it follows that
    \[
        [E]=r^*\alpha(E)+i_{p*}\bigl(\beta(E)-\chi(\cO_D)\alpha(E)\bigr).
    \]
    Conversely, \((\alpha,\beta)r^*u=(u,\chi(\cO_D)u)\) and
    \((\alpha,\beta)i_{p*}v=(0,v)\), proving the first assertion.
    For an elliptic curve, \(H^1(D,\QQ)\) is simple and determines
    its isogeny class. Only finitely many such classes occur among
    the simple constituents of \(\bigoplus_j H^{2j+1}(F,\QQ)(j)\).

    The elliptic case also follows over any algebraically closed
    field of characteristic zero using numerical motives. In the
    semisimple category of rational numerical motives
    \cite{jannsen1992motives}, \(h(F)\) has finite length.
    The simple motives \(h^1(D)\) are classified up to isogeny
    \cite[\S3]{scholl1994classical} and remain nonzero modulo
    numerical equivalence since \(\operatorname{tr}(\id_{h^1(D)})=-2\).
    Write \(A^i(F)_\QQ=\Hom(\mathbf 1,h(F)(i))\). The contribution
    of \(h^1(D)\) to \(A^i(F\times D)_\QQ\) is
    \[
        \Hom(\mathbf 1,h(F)\otimes h^1(D)(i))
        \simeq\Hom(h^1(D)(1-i),h(F)).
    \]
    Since only \(0\leqslant i\leqslant\dim F+1\) occur, these groups
    vanish outside finitely many isogeny classes. Thus
    \(A^i(F\times D)_\QQ\simeq A^i(F)_\QQ\oplus A^{i-1}(F)_\QQ\),
    and the same argument gives the integral isomorphism.
\end{pf}

\begin{lem}\label{lem:restrictproduct}
    If \(g(D)\geqslant1\), restriction to the fiber over \(p\)
    defines a continuous map
    \[
        \begin{aligned}
            R_p\colon\Stab(F\times D)&\to\Stab(F),\\
            (Z,\cP)&\longmapsto(Z\circ i_{p*},\cP_p),
        \end{aligned}
        \qquad\text{ where }
        \cP_p(\phi)=\{A\in D^b(F)\mid i_{p*}A\in\cP(\phi)\}.
    \]
    Moreover, two stability conditions with the same central charge
    and the same restrictions to all fibers coincide.
\end{lem}

\begin{pf}
    Applying \cite[Lemma~3.7]{li2026products} to the rotated hearts
    gives
    \[
        E\in\cP(\phi)\quad\to\quad
        E_p\coloneq i_{p*}Li_p^*E\in\cP([\phi,\phi+1]).
    \]
    Since \(i_p^!E\simeq Li_p^*E[-1]\), the subcategories
    \(\cP_p(\phi)\) form a slicing by
    \cite[Proposition~3.3]{li2026stability}. The support property
    restricts to \(\Knum(F)\) since \(\beta i_{p*}=\id\).
    Moreover, \(i_{p*}\) preserves HN filtrations, so
    \[
        \phi_{\cP_p}^\pm(A)=\phi_{\cP}^\pm(i_{p*}A),\qquad
        d(\cP_p,\cQ_p)\leqslant d(\cP,\cQ).
    \]
    This proves continuity of \(R_p\).

    Suppose that \((Z,\cP_1)\) and \((Z,\cP_2)\) agree on all fibers.
    For \(0\ne E\in\cP_1((0,1])\), choose \(p\) with \(Li_p^*E\ne0\).
    The preceding phase bounds give \(E_p\in\cP_1((0,2])\) and
    \(E_p[-1]\in\cP_1((-1,1])\). The same inclusions hold for
    \(\cP_2\) since the restrictions agree. By adjunction,
    \[
        \Hom(E,E_p)\simeq\End(Li_p^*E)
        \simeq\Hom(E_p[-1],E)\ne0.
    \]
    Interchanging \(\cP_1\) and \(\cP_2\) gives the reverse
    comparisons. Hence \(\cP_1=\cP_2\) by
    \cite[Lemmas~2.14 and~2.15]{li2026products}. This argument only uses equality of the
    central charges on \(K_0\), so it also applies to stability
    conditions defined with respect to different quotient lattices.
\end{pf}

\begin{thm}\label{thm:elliptic}
    Let \(D\) be an elliptic curve for which \((\alpha,\beta)\)
    is an isomorphism as in Lemma~\ref{lem:lattice}. There is a
    continuous map
    \[
        \Stab(F)\times\RR_{>0}\to\Stab(F\times D),
        \qquad(\sigma,t)\longmapsto T_t(\sigma)
    \]
    such that, for \(\sigma=(Z,\cP)\),
    \[
        Z_{T_t(\sigma)}=W_t\coloneq Z\circ\beta-itZ\circ\alpha,
        \qquad R_pT_t(\sigma)=\sigma\quad\text{ for }p\in D.
    \]
    If \(Z\) and \(t\) are rational and \(\sigma\) is geometric,
    then \(T_t(\sigma)\) is geometric.

    Moreover, fix a Euclidean norm on \(\Knum(F)_\RR\).
    If \(\|[A]\|\leqslant C|Z(A)|\) for every \(\sigma\)-semistable
    \(A\), then every \(T_t(\sigma)\)-semistable \(E\) satisfies
    \begin{equation}\label{eq:prod}
        t^2\|\alpha(E)\|^2+\|\beta(E)\|^2\leqslant C^2|W_t(E)|^2.
    \end{equation}
\end{thm}

\begin{pf}
    Suppose first that \(Z(\Knum(F))\subseteq\QQ+i\QQ\) and
    \(t\in\QQ_{>0}\). Let \(\tau_t=(W_t,\cP_t)\) be the stability
    condition of \cite[\S5]{liu2021stability} with both parameters
    equal to \(t\). Set \(H=\cO_D(p_0)\) and
    \(E(n)=E\otimes q_D^*H^{\otimes n}\). The exact sequence at
    \(p_0\) gives \([Rr_*E(n)]=n\alpha(E)+\beta(E)\).
    Writing \(Z\alpha=a+ic\) and \(Z\beta=b+id\), we obtain
    \[
        W_t=b+tc+i(d-ta)=Z\circ\beta-itZ\circ\alpha.
    \]
    By \cite[Theorem~4.10 and Corollaries~4.26--4.27]{cheng2025bridgeland},
    \(R_p\tau_t=\sigma\) for every \(p\), and \(i_{p*}\) takes
    a \(\sigma\)-stable object to a \(\tau_t\)-stable object of
    the same phase. In particular, \(\tau_t\) is geometric whenever
    \(\sigma\) is geometric, since \(i_{p*}\cO_x=\cO_{(x,p)}\).
    By Lemma~\ref{lem:restrictproduct}, the construction commutes
    with rescaling by an element of \(\QQ(i)^\times\), as long
    as we use the same lift of its argument on both sides.

    We claim that for \(L\in\Pic^0(D)\),
    \[
        A\in\cP(\phi)\quad\to\quad
        A\boxtimes L\in\cP_t(\phi-\tfrac12).
    \]
    For \(A\ne0\), rescale by \(i/Z(A)\) and choose the lift with
    \(\phi=1/2\). Set \(\cA=\cP((0,1])\) and let \(\cA_D\) be the
    corresponding relative heart. If \(0\ne K\subseteq A\boxtimes L\)
    in \(\cA_D\), then for \(n\gg0\),
    \[
        0\ne Rr_*K(n)\subseteq
        A\otimes_\CC H^0(D,L\otimes H^{\otimes n}).
    \]
    The right-hand side is semistable of phase \(1/2\). Hence
    \(na(K)+b(K)\) and \(nc(K)+d(K)\) are nonnegative for
    \(n\gg0\), so \(a(K),c(K)\geqslant0\).

    Choose \(L'\in\Pic^0(D)\) with \(L\otimes L'\not\simeq\cO_D\)
    and set \(P(B)=Rr_*(B\otimes q_D^*L')\). For \(B\in\cA_D\),
    two sections of \(H^{\otimes n}\) without common zeros give,
    for \(n\gg0\), a triangle
    \[
        P(B)\to P(B(n))^{\oplus2}
        \to P(B(2n))\to P(B)[1].
    \]
    The middle terms belong to \(\cA\), so \(P(B)\) has
    \(\cA\)-cohomology only in degrees zero and one. Thus
    \(H^0_\cA P\) is left exact on \(\cA_D\). Since
    \(P(A\boxtimes L)=A\otimes_\CC R\Gamma(D,L\otimes L')=0\),
    we have \(H^0_\cA(P(K))=0\). Tensoring by \(q_D^*L'\)
    preserves numerical classes, so
    \[
        d(K)=-\Im Z\bigl(H^1_\cA(P(K))\bigr)\leqslant0.
    \]
    If \(c(K)=0\), then \(nc(K)+d(K)\geqslant0\) forces \(d(K)=0\).
    Thus \(Rr_*K(n)\) would have phase one, a contradiction.
    We conclude that every such subobject satisfies
    \[
        c(K)>0,\qquad \frac{d(K)-ta(K)}{tc(K)}\leqslant0.
    \]
    By the definition of the tilt in \cite{liu2021stability},
    \((A\boxtimes L)[1]\) lies in the heart \(\cP_t((0,1])\).
    Its central charge is \(-t|Z(A)|\), so it is semistable of
    phase one. This proves the claim.

    Identify \(D\) with its dual and let \(\mathscr F\) be the
    Fourier--Mukai transform along \(D\) with kernel the normalized
    Poincaré bundle. Then we have
    \[
        \begin{aligned}
            (\alpha,\beta)(\mathscr F E)&=(\beta(E),-\alpha(E)),\\
            \mathscr F(i_{p*}A)&\simeq A\boxtimes L_p
                            \qquad \text{ for }L_p\in\Pic^0(D),\\
            W_{1/t}(\mathscr F E)&=-\tfrac{i}{t}W_t(E).
        \end{aligned}
    \]
    Pulling back \(\tau_{1/t}\) along \(\mathscr F\) and rescaling
    by \(it\) with phase shift \(1/2\) gives a stability condition
    with charge \(W_t\) and slicing
    \(\cQ(\phi)=\mathscr F^{-1}\cP_{1/t}(\phi-\tfrac12)\).
    By the claim, \(i_{p*}\) takes \(\cP(\phi)\) into \(\cQ(\phi)\)
    for every \(p,\phi\). Applying \(i_{p*}\) to the HN filtration
    of any object of \(D^b(F)\) shows that the restriction is
    \(\sigma\). Lemma~\ref{lem:restrictproduct} therefore gives
    \(\mathscr F\cP_t(\phi)=\cP_{1/t}(\phi-\tfrac12).\)

    Let \(E\) be \(\tau_t\)-semistable. Set \(x=Z(\alpha(E))\),
    \(y=Z(\beta(E))\) and \(Q(v)=C^2|Z(v)|^2-\|v\|^2\).
    Apply \cite[Lemma~5.7]{liu2021stability} to \(E\) and
    \(\mathscr F E\) with coefficients \(t/C^2\) and \(1/(tC^2)\),
    respectively. Since \(\Im(y\overline{-x})=\Im(x\overline y)\),
    \[
        \begin{aligned}
            \Im(x\overline y)+\frac{t}{C^2}Q(\alpha(E))&\geqslant0,\\
            \Im(x\overline y)+\frac{1}{tC^2}Q(\beta(E))&\geqslant0.
        \end{aligned}
    \]
    Adding and multiplying by \(tC^2\), we find
    \[
        \begin{aligned}
            t^2\|\alpha(E)\|^2+\|\beta(E)\|^2
            &\leqslant C^2\bigl(t^2|x|^2+|y|^2+2t\Im(x\overline y)\bigr)\\
            &=C^2|y-itx|^2=C^2|W_t(E)|^2.
        \end{aligned}
    \]
    This proves \eqref{eq:prod} on the full numerical lattice for
    rational \(Z\) and \(t\).

    We now extend the construction by deformation. For
    \(\sigma'=(Z',\cP')\) close to \(\sigma\), set
    \(\delta=d(\cP',\cP)\). If \(A\) is \(\sigma'\)-semistable of
    phase \(\phi\), its \(\sigma\)-HN phases lie in
    \([\phi-\delta,\phi+\delta]\). Thus
    \[
        \begin{aligned}
            \|[A]\|&\leqslant C m_\sigma(A),\\
            |Z'(A)|&\geqslant\Re(e^{-i\pi\phi}Z(A))
                        -\|Z'-Z\|_{\mathrm{op}}\|[A]\|\\
            &\geqslant\bigl(\cos(\pi\delta)-C\|Z'-Z\|_{\mathrm{op}}\bigr)
                        m_\sigma(A).
        \end{aligned}
    \]
    Thus the support property for \(\sigma'\) holds with constant
    \[
        C(\sigma')=\frac{C}{\cos(\pi\delta)-C\|Z'-Z\|_{\mathrm{op}}}
        \to C\qquad\text{ as }\sigma'\to\sigma.
    \]

    We now choose a neighborhood of \(\sigma\) on which the forgetful
    map is a homeomorphism onto an open ball and \(C(\sigma')\leqslant C_0\).
    Restrict \(t\) to an open interval with lower bound \(t_->0\).
    For the product norm \(\|v\|_\times^2=\|\alpha(v)\|^2+\|\beta(v)\|^2\),
    \eqref{eq:prod} gives the uniform constant
    \(K=C_0\max\{1,t_-^{-1}\}\) whenever \(Z\) and \(t\) are rational.
    At any such pair with product charge \(W_0\), the support property
    holds with respect to \(Q_0(v)=K^2|W_0(v)|^2-\|v\|_\times^2\).
    If \(\|W-W_0\|_{\mathrm{op}}<1/(2K)\), then
    \[
        Q_0(v)\leqslant
        \bigl(K^2\|W-W_0\|_{\mathrm{op}}^2-1\bigr)\|v\|_\times^2<0
        \qquad\text{ for }0\ne v\in\ker W.
    \]
    By \cite[Theorem~1.2]{bayer2019short}, the stability condition
    over \(W_0\) extends continuously over this ball. The radius
    is independent of the rational pair. By density and continuity
    of \((Z,t)\mapsto W_t\), we may shrink the neighborhood so that
    all its charges lie in one such ball centered at a rational
    pair in the neighborhood.

    Since \(\alpha i_{p*}=0\) and \(\beta i_{p*}=\id\), we have
    \(W_t\circ i_{p*}=Z\). Along any path from the chosen rational
    pair, the restriction of the lift and the original family
    therefore lift the same path of central charges. They agree
    at the starting point, hence along the whole path by continuity
    of \(R_p\) and uniqueness of path lifts. By
    Lemma~\ref{lem:restrictproduct}, the local lifts agree on
    overlaps and recover the original construction for rational
    \(Z,t\). This defines \(T_t(\sigma)\) continuously.

    Finally, choose rational pairs \((\sigma_j,t_j)\to(\sigma,t)\)
    and set \(\tau_j=T_{t_j}(\sigma_j)\), \(\tau=T_t(\sigma)\).
    Write \(C_j=C(\sigma_j)\) and
    \(\delta_j=d(\cP_{\tau_j},\cP_\tau)\).
    For a \(\tau\)-semistable \(E\), apply \eqref{eq:prod} to its
    \(\tau_j\)-HN factors and use the triangle inequality to obtain
    \[
        \bigl(t_j^2\|\alpha(E)\|^2+\|\beta(E)\|^2\bigr)^{1/2}
        \leqslant C_jm_{\tau_j}(E)
        \leqslant\frac{C_j|Z_{\tau_j}(E)|}{\cos(\pi\delta_j)}
        \qquad\text{ for }j\gg0.
    \]
    As \(C_j\to C\) and \(\delta_j\to0\), this gives \eqref{eq:prod}.
\end{pf}

To increase the Kodaira dimension, we restrict the construction
on a product of two elliptic curves to a curve of genus five.

\begin{prop}\label{prop:genus}
    For each \(F\) there is a smooth projective curve \(C\) of
    genus five such that every continuous map
    \(h\colon S\to\Stab(F)\) from a paracompact Hausdorff space
    admits a continuous lift
    \[
        h_C\colon S \to \Stab(F\times C),\qquad
        R_ph_C=h\quad\text{ for }p\in C.
    \]
    If \(h(s_0)\) is rational at a given \(s_0\in S\), the lift can
    be chosen so that \(h_C(s_0)\) is rational. If \(h(s_0)\) is
    also geometric, then so is \(h_C(s_0)\).
\end{prop}

\begin{pf}
    Let \(f_i\colon D_i\to\PP^1\), \(i=1,2\), be double covers by
    elliptic curves with disjoint branch divisors \(B_i\).
    Then \(C=D_1\times_{\PP^1}D_2\) is smooth, and it is connected
    since the two quadratic extensions are distinct. Set
    \(L_i=f_i^*\cO_{\PP^1}(1)\). As \(C\) is the inverse image
    of the diagonal under \(f_1\times f_2\), adjunction gives
    \[
        \cO(C)\simeq L_1\boxtimes L_2,\qquad
        2g(C)-2=C^2=2\deg L_1\deg L_2=8.
    \]
    The third intermediate double cover \(D_3\to\PP^1\) is branched
    along \(B_1+B_2\), so \(g(D_3)=3\). The character decomposition
    for the action of \((\ZZ/2)^2\) gives
    \[
        H^1(C,\QQ)\simeq\bigoplus_{i=1}^3 H^1(D_i,\QQ).
    \]

    For a very general choice of \(B_1,B_2\),
    Lemma~\ref{lem:lattice} applies to \((F,D_1)\),
    \((F\times D_1,D_2)\) and \((F,C)\).
    Indeed, varying either set of four branch points gives a
    dominant map to the moduli space of elliptic curves.
    For fixed \(D_1\) there are only finitely many isogeny classes
    to exclude for \(D_2\). Moreover, \(B_1+B_2\) varies dominantly
    in the hyperelliptic moduli space of genus three. A very general
    such Jacobian is simple \cite{zarhin2000hyperelliptic}, and we
    may avoid the finitely many isogeny classes corresponding to
    simple constituents of \(\bigoplus_jH^{2j+1}(F,\QQ)(j)\).
    These exclusions give a countable union of proper Hodge loci.
    The decomposition of \(H^1(C,\QQ)\) then gives the last assertion.

    Let \(j\colon F\times C\hookrightarrow A=F\times D_1\times D_2\)
    be the inclusion and \(r_1\) the projection to \(F\times D_1\).
    Then \(r_1j\) is induced by the double cover \(C\to D_1\).
    Pushforward along this cover doubles the rank and preserves the
    Euler characteristic. Thus in the coordinates of
    Lemma~\ref{lem:lattice}, \((r_1)_*j_*(u,v)=(2u,v)\).
    In particular, \(j_*\) is injective on numerical classes.

    For \(h(s)=(Z,\cP)\), apply Theorem~\ref{thm:elliptic} twice
    with the same parameter \(t\), obtaining \(\tau_t=(W_t,\cP_t)\)
    on \(A\). Write \(v_{ij}\in\Knum(F)\) for the four coordinates
    of \(v\in\Knum(A)\), where the indices \(0,1\) denote
    \(\beta,\alpha\), respectively, in each direction. Then
    \[
        W_t(v)=Z(v_{00})-itZ(v_{10}+v_{01})-t^2Z(v_{11}).
    \]
    Fix a Euclidean norm on \(\Knum(F)_\RR\) and let \(C_0\) be
    a locally bounded constant for the support property of \(h(s)\).
    Applying \eqref{eq:prod} twice, with the induced weighted norm
    on \(\Knum(F\times D_1)_\RR\), gives
    \[
        \|v\|_t^2\coloneq\sum_{i,j=0}^1 t^{2(i+j)}\|v_{ij}\|^2
        \leqslant C_0^2|W_t(v)|^2
    \]
    for every \(\tau_t\)-semistable class \(v\).

    Let \(L=\cO_A(F\times C)\) and \(W'_t=W_t\circ(-\otimes L)\).
    As \(\deg L_i=2\), tensoring by \(L_i\) sends
    \((\alpha,\beta)\) to \((\alpha,\beta+2\alpha)\). Hence
    \[
        \begin{aligned}
            (W'_t-W_t)(v)&=2Z(v_{10}+v_{01})+(4-4it)Z(v_{11}),\\
            |(W'_t-W_t)(v)|&\leqslant
             C_0\|Z\|_{\mathrm{op}}\left(\frac8t+\frac4{t^2}\right)|W_t(v)|
        \end{aligned}
    \]
    on semistable classes. Fix \(0<\eta<1/32\). For \(t\gg0\) the
    coefficient \(\epsilon_t=C_0\|Z\|_{\mathrm{op}}(8/t+4/t^2)\)
    is less than \(\sin(\pi\eta)\).

    To apply Theorem~\ref{thm:angular}, let \(I=(a,b)\) have length
    less than one and set \(u=(a+b)/2\). For a strict subobject
    \(B\subseteq E\) in \(\cP_t(I)\),
    \[
        \cos\bigl(\pi(b-a)/2\bigr)m_{\tau_t}(B)
        \leqslant\Re(e^{-i\pi u}W_t(B))
        \leqslant\Re(e^{-i\pi u}W_t(E)).
    \]
    Since \(\|[B]\|_t\leqslant C_0m_{\tau_t}(B)\), only finitely
    many classes occur. The same projection is additive and bounded
    below by a positive constant on nonzero objects by discreteness
    of the lattice and the support property. Thus \(E\) has finite
    strict length.

    Theorem~\ref{thm:angular} now gives a slicing \(\cQ_t\) for
    \(W'_t\) with \(d(\cQ_t,\cP_t)\leqslant\eta\). For
    \(0\ne E\in\cQ_t(\phi)\), projection of the \(\tau_t\)-HN
    factors onto the ray of phase \(\phi\) gives
    \[
        \begin{aligned}
            |W'_t(E)|&\geqslant
             \bigl(\cos(\pi\eta)-\epsilon_t\bigr)m_{\tau_t}(E),\\
            \|[E]\|_t&\leqslant
             \frac{C_0}{\cos(\pi\eta)-\epsilon_t}|W'_t(E)|.
        \end{aligned}
    \]
    Hence \(\tau'_t=(W'_t,\cQ_t)\) is a stability condition.

    Let \(R_{p_1,p_2}\) denote successive restriction to the fiber
    over \((p_1,p_2)\in D_1\times D_2\). Since \(L\) is trivial
    on this fiber, \(\tau_t\otimes L^{-1}\) restricts to \(h(s)\).
    The restriction of \(\tau'_t\) has the same central charge \(Z\),
    and its slicing is at distance at most \(\eta\) from \(\cP\)
    by Lemma~\ref{lem:restrictproduct}. It therefore coincides
    with \(h(s)\) by \cite[Lemma~6.4]{bridgeland2007stability}.
    As \(\tau'_t\) and \(\tau_t\otimes L^{-1}\) have the same
    central charge \(W'_t\), applying Lemma~\ref{lem:restrictproduct}
    first on each fiber over \(D_2\) and then on \(A\) gives
    \[
        \tau'_t=\tau_t\otimes L^{-1},\qquad
        d(\cP_t,\cP_t\otimes L^{-1})\leqslant\eta.
    \]

    Since \(C_0\) is locally bounded, we can choose an open cover
    \((U_l)\) of \(S\) and constants \(t_l>0\) such that
    \(\epsilon_t<\sin(\pi\eta)\) on \(U_l\) for \(t\geqslant t_l\).
    For a subordinate partition of unity \((\lambda_l)\), the
    continuous function \(t(s)=\sum_l\lambda_l(s)t_l\) satisfies
    the same inequality at every \(s\). Adding a nonnegative
    constant, we may assume that \(t(s_0)\) is rational.

    For \(t=t(s)\) and \(0\ne E\in\cP_t(\phi)\) we obtain
    \[
        \phi^-_{\cP_t}(E\otimes L^{-1}[1])
        \geqslant\phi+1-\eta>\phi.
    \]
    By \cite[Lemmas~3.17 and~3.25]{li2026stability}, the divisor
    \(j\) therefore induces
    \[
        h_C(s)=(W_t\circ j_*,\cQ),\qquad
        \cQ(\phi)=\{B\in D^b(F\times C)\mid j_*B\in\cP_t(\phi)\}.
    \]
    Injectivity of \(j_*\) gives the support property on
    \(\Knum(F\times C)\). Since \(j_*\) preserves HN phases, the
    induced family is continuous. For \(p\in C\) with image
    \((p_1,p_2)\), we have \(R_ph_C(s)=R_{p_1,p_2}(\tau_t)=h(s)\).
    If \(h(s_0)\) is rational, so is \(W_{t(s_0)}\circ j_*\).
    If \(h(s_0)\) is also geometric, then \(\tau_{t(s_0)}\) is
    geometric by Theorem~\ref{thm:elliptic}. A proper nonzero
    subobject of a point sheaf in the induced slice would give
    one in the ambient slice under \(j_*\). Thus \(h_C(s_0)\)
    is geometric.
\end{pf}

\section{Realization of hyperplane arrangements and applications}\label{sec:linear}
In this section, we combine the constructions of
Sections~\ref{sec:slicings}--\ref{sec:product} to prove
Theorem~\ref{thm:main}. We then apply the rational case to two
cycle arrangements to deduce Corollary~\ref{cor:intro}.

Let \(V\) be a finite-dimensional complex vector space. A hyperplane arrangement \(\cA=\{H_1,\ldots,H_m\}\) in \(V\) is a finite collection of distinct affine hyperplanes. It is central if every \(H_i\) contains the origin. A central arrangement is essential if \(\bigcap_i H_i=\{0\}\), and is rational if there exists a basis of \(V\) with respect to which all its hyperplanes admit defining linear forms with rational coefficients. For a central arrangement, choose nonzero linear forms \(\alpha_i\in V^\vee\) such that \(H_i=\ker\alpha_i\). We write
\[
    M(\cA)=V\setminus\bigcup_{i=1}^m H_i
\]
for its complement, and \(\rho\colon M(\cA)^{\ab}\to M(\cA)\) for its universal abelian cover, i.e. the connected covering corresponding to the commutator subgroup of \(\pi_1(M(\cA))\).

\begin{lem}\label{lem:exp}
    If \(V\subseteq\CC^m\) is a linear subspace whose coordinate restrictions are nonzero and pairwise nonproportional, the coordinatewise exponential restricts to the universal abelian cover
    \[
        \exp^{-1}(V)\to V\cap(\CC^*)^m.
    \]
    If defining forms are repeated up to nonzero scalar, each connected component of the pullback cover has the same description after retaining one form for each hyperplane.
\end{lem}

\begin{pf}
    Set \(U=V\cap(\CC^*)^m\). Any two distinct points of \(U\)
    lie on a complex line meeting the arrangement in finitely many
    points, so \(U\) is path connected. The positively oriented
    meridians \(\gamma_j\) about the hyperplanes \(V\cap\{z_j=0\}\)
    form a basis of \(H_1(U,\ZZ)\)
    \cite{orlik1992arrangements,suciu2014hyperplane}. Since
    \[
        \frac{1}{2\pi i}\int_{\gamma_j}\frac{dz_l}{z_l}=\delta_{jl},
    \]
    the inclusion induces an isomorphism
    \(H_1(U,\ZZ)\simeq\pi_1((\CC^*)^m)=\ZZ^m\). Thus the pullback
    of the exponential cover is connected and corresponds to the
    commutator subgroup of \(\pi_1(U)\).

    If \(z_l=c z_j\) on \(V\) for \(c\in\CC^*\), then \(e^{w_l-w_j}=c\).
    On each connected component the difference \(w_l-w_j\) is
    constant. Adding back the omitted coordinates with these
    fixed differences inverts the projection.
\end{pf}

Let \(v_1,\ldots,v_m\) be nonzero vectors in a real vector space
\(V\). For a subspace \(W\subseteq V\), let
\[
    U_W=\{z\in\Hom_\RR(W,\CC)\mid z(v_i)\ne0
                       \text{ whenever }v_i\in W\},\qquad U=U_V.
\]

\begin{lem}\label{lem:localize}
    If \(W\) is spanned by some of the \(v_i\), then restriction
    \(p\colon U\to U_W\) admits a continuous section.
    Moreover, \(U_W^{\ab}\) is a retract of \(U^{\ab}\).
\end{lem}

\begin{pf}
    Choose a linear right inverse \(\ell\) to restriction and
    \(\nu\in\Hom_\RR(V,\CC)\) such that
    \(\nu|_W=0\) and \(\nu(v_i)\ne0\) for every \(v_i\notin W\).
    As in \cite[Proposition~3.1]{chen2026non}, set
    \[
        h(z)=\ell(z)+c(z)\nu,\qquad
        c(z)=1+\max_{v_i\notin W}
                 \left|\frac{\ell(z)(v_i)}{\nu(v_i)}\right|,
    \]
    taking the maximum to be zero if all \(v_i\) lie in \(W\).
    Then \(h(z)|_W=z\), and for \(v_i\notin W\) the triangle
    inequality gives \(|h(z)(v_i)|\geqslant|\nu(v_i)|>0\).
    Thus \(h\) is a section of \(p\). Since homomorphisms preserve
    commutators, both maps lift to the universal abelian covers.
    With compatible base points, uniqueness of lifts gives
    \(\widehat p\widehat h=\id\).
\end{pf}

In Theorem~\ref{thm:retract}, Lemma~\ref{lem:exp} identifies
\(\widehat U_\pi\) with \(U_\pi^{\ab}\) after retaining one form
for each hyperplane. For \(W\subseteq V_\pi\) spanned by some
of the \([S_i]\), Lemma~\ref{lem:localize} gives
\[
    U_W^{\ab}\xrightarrow{j\widehat h}\Sigma
       \xrightarrow{\widehat p R}U_W^{\ab},\qquad
    (\widehat p R)(j\widehat h)=\id.
\]

We now prove the following more precise form of Theorem~\ref{thm:main}.

\begin{thm}\label{thm:realization}
    Let \(\cA\) be a finite essential central arrangement of \(m\)
    hyperplanes in \(V=\CC^r\). For every \(d\geqslant3\) and
    \(3\leqslant\kappa\leqslant d\), there exist a smooth projective
    complex \(d\)-fold \(X\) of Kodaira dimension \(\kappa\) and a
    linear section of \(\Stab(X)\) of codimension \(m-r\) with a
    connected component \(S\) admitting maps
    \[
        M(\cA)^{\ab}\xrightarrow{j} S\xrightarrow{R}M(\cA)^{\ab},
        \qquad Rj=\id.
    \]
    Here \(R\) is a holomorphic submersion lifting the map
    \(S\to M(\cA)\) induced by the forgetful map, and \(j\) is
    continuous. 

    If \(\cA\) is rational, we can choose \(X\) depending on
    \(\cA\) so that \(S\) is an entire connected component of
    \(\Stab(X)\).
    In this case there is an inclusion
    \(V^\vee\hookrightarrow\Knum(X)\otimes\CC\) such that
    \(\rho R(\sigma)=Z_\sigma|_{V^\vee}\).

    In both cases, let \(\Sigma_0\) be the component of \(\Stab(X)\)
    containing \(S\). There is an autoequivalence \(\Phi\) acting
    trivially on \(\Knum(X)\) such that the components
    \(\Sigma_k=\Phi^k(\Sigma_0)\), \(k\in\ZZ\), are pairwise distinct
    and only \(\Sigma_0\) meets the geometric locus. Each \(\Phi^k\)
    preserves the central charge and carries \(S\) to a component
    of the same linear section in \(\Sigma_k\).
\end{thm}

\begin{pf}
    We first construct the retraction on an entire component for
    a nonempty essential rational central arrangement \(\cB\) in
    a complex vector space \(W\). Choose rational defining forms
    \(\beta_l\) in suitable coordinates and a real point
    \(w\in M(\cB)\). Changing signs if necessary, we may assume
    that \(\beta_l(w)>0\) for all \(l\). Since \(\cB\) is essential,
    the lattice \(\Lambda=\sum_l\ZZ\beta_l\) satisfies
    \(\Lambda\otimes_\ZZ\CC=W^\vee\). By Theorem~\ref{thm:integral},
    there is a small resolution \(\pi\colon X_3\to Y\) with
    exceptional classes \(\iota(\beta_l)\), each occurring on at
    least two disjoint curves. Under the identification
    \(\Hom_\RR(V_\pi,\CC)\simeq W\), Lemma~\ref{lem:exp} yields
    $U_\pi=M(\cB)$, and $\widehat U_\pi\simeq M(\cB)^{\ab}$.

    By Theorem~\ref{thm:retract} and Proposition~\ref{prop:twist},
    we obtain \(\Phi_3\), a component \(\Sigma\subset\Stab(X_3)\)
    and maps
    \[
        M(\cB)^{\ab}\xrightarrow{j_3}\Sigma
        \xrightarrow{R_3}M(\cB)^{\ab},\qquad
        R_3j_3=\id,\qquad \rho_{\cB} R_3(\sigma)=Z_\sigma|_{W^\vee},
    \]
    where \(\rho_{\cB}\) is the covering map and \(j_3(u^0)\) is
    rational and geometric. Set
    \[
        D=\prod_{a=1}^{d-\kappa}E_a\times
          \prod_{b=1}^{\kappa-3}C_b,\qquad X=X_3\times D,
    \]
    where an empty product is a point. Choose the elliptic curves
    \(E_a\) successively by Lemma~\ref{lem:lattice} and the curves
    \(C_b\) of genus five by Proposition~\ref{prop:genus}. Then
    \(\dim X=d\). Since \(K_{X_3}\) is big, the product formula for
    pluricanonical sections gives \(\kappa(X)=3+(\kappa-3)=\kappa\).

    Fix a point on each curve and let \(i\colon X_3\hookrightarrow X\)
    be the resulting inclusion. Write \(F\) for the composite of
    the fiber restrictions. Since \(M(\cB)^{\ab}\) is paracompact,
    successive applications of Theorem~\ref{thm:elliptic} with
    \(t=1\) and Proposition~\ref{prop:genus} give a continuous lift
    \(j_{\cB}\colon M(\cB)^{\ab}\to\Stab(X)\) of \(j_3\) with
    \(Fj_{\cB}=j_3\) and \(j_{\cB}(u^0)\) rational and geometric. Let
    \(\Sigma_0\) be the component containing \(\sigma_0=j_{\cB}(u^0)\).
    By connectedness \(F(\Sigma_0)\subseteq\Sigma\). Thus
    \[
        R_{\cB}=R_3F|_{\Sigma_0},\qquad R_{\cB}j_{\cB}=R_3j_3=\id,\qquad
        \rho_{\cB} R_{\cB}(\sigma)=(Z_\sigma\circ i_*)|_{W^\vee}.
    \]
    Since \((\operatorname{pr}_{X_3})_*i_*=\id\), we identify
    \(W^\vee\) with its image under \(i_*\). The map \(\rho_{\cB} R_{\cB}\)
    is the forgetful map followed by the surjective linear
    restriction \(Z\mapsto Z|_{W^\vee}\). As both the forgetful
    map and \(\rho_{\cB}\) are locally biholomorphic, \(R_{\cB}\) is a
    holomorphic submersion.

    Let \(\Phi\) be the autoequivalence with kernel
    \(\mathcal{K}_{\Phi_3}\boxtimes\cO_{\Delta_D}\), where
    \(\mathcal{K}_{\Phi_3}\) is the kernel of \(\Phi_3\). Since
    \(\Phi(A\boxtimes B)\simeq\Phi_3(A)\boxtimes B\) and exterior
    products generate \(\Knum(X)\) by Lemma~\ref{lem:lattice},
    we have \(\Phi_*=\id\). Moreover, \(\Phi i_*\simeq i_*\Phi_3\),
    so for \(\Sigma_k=\Phi^k(\Sigma_0)\) we have
    \[
        F(\Phi^k\sigma)=\Phi_3^k F(\sigma),\qquad
        F(\Sigma_k)\subseteq\Phi_3^k(\Sigma).
    \]
    By Proposition~\ref{prop:twist}, \(\Sigma_k\) are
    pairwise distinct. A geometric stability condition restricts
    to a geometric one, since \(i_*\) is exact and faithful on the
    induced slices and sends point sheaves to point sheaves.
    Hence only \(\Sigma_0\) meets the geometric locus.

    For a nonempty rational arrangement \(\cA\), take
    \(\cB=\cA\), \(W=V\) and \(S=\Sigma_0\). Then
    \(R=R_{\cB}\) and \(j=j_{\cB}\) give the required maps.

    For an arbitrary arrangement \(\cA\) with \(m>0\), we apply the
    same construction to the coordinate hyperplanes in \(W=\CC^m\),
    taking \(\beta_l\) to be the \(l\)-th coordinate function.
    For each \(l\), choose an exceptional curve \(C_l\) of class
    \(\iota(\beta_l)\) on \(X_3\). Write \(\iota_l\colon C_l\hookrightarrow X\)
    for its inclusion via \(i\) and set
    \[
        S_l=(\iota_l)_*\cO_{C_l}(-1),\qquad
        G(\sigma)=\bigl(Z_\sigma(S_1),\ldots,Z_\sigma(S_m)\bigr).
    \]
    The classes \([S_l]\) are linearly independent. Identifying
    \(M(\cB)^{\ab}\) with \(\CC^m\) by Lemma~\ref{lem:exp}, we have
    \[
        \exp\circ R_{\cB}=G|_{\Sigma_0},\qquad
        Gj_{\cB}=\exp,\qquad j_{\cB}(u^0)=\sigma_0.
    \]

    Fix \(v^0\in M(\cA)\) and rescale the defining forms so that
    \(\alpha_l(v^0)=Z_{\sigma_0}(S_l)\). Since \(\cA\) is essential,
    \(\alpha=(\alpha_1,\ldots,\alpha_m)\) identifies \(\CC^r\) with
    the subspace \(L=\alpha(\CC^r)\). By Lemma~\ref{lem:exp},
    \[
        M(\cA)\simeq L\cap(\CC^*)^m,\qquad
        M(\cA)^{\ab}\simeq\widehat M\coloneq\exp^{-1}(L).
    \]
    Let \(S\) be the connected component of \(G^{-1}(L)\) through \(\sigma_0\).
    Since \(\widehat M\) is connected and contains \(u^0\), the
    identity \(Gj_{\cB}=\exp\) gives \(j_{\cB}(\widehat M)\subseteq S\).
    Similarly, \(\exp\circ R_{\cB}=G|_{\Sigma_0}\) gives
    \(R_{\cB}(S)\subseteq\widehat M\). Thus
    \[
        R=R_{\cB}|_S,\qquad j=j_{\cB}|_{\widehat M},\qquad
        Rj=\id,\qquad \alpha\circ\rho\circ R=G|_S.
    \]
    The evaluation \(Z\mapsto(Z(S_l))_l\) is surjective since
    the classes \([S_l]\) are independent. As the forgetful map
    is locally biholomorphic, \(S\) has codimension \(m-r\) and
    \(G|_S\) is a submersion to \(L\). Hence \(R\) is a holomorphic
    submersion. Since \(\Phi_*=\id\), we have \(G\Phi^k=G\).
    Thus \(\Phi^k(S)\) is a component of the same linear section
    in \(\Sigma_k\).

    If \(m=0\), then \(V=0\) and \(M(\cA)^{\ab}\) is a point.
    Take \(X,\Phi,\Sigma_0,\sigma_0\) from the case of one coordinate
    hyperplane and set \(S=\Sigma_0\). The constant map \(R\) has
    the section \(j(*)=\sigma_0\).

    In all cases, the maps
    \[
        M(\cA)^{\ab}\xrightarrow{j_k=\Phi^k j}\Phi^k(S)
        \xrightarrow{R_k=R\Phi^{-k}}M(\cA)^{\ab}
    \]
    satisfy \(R_kj_k=\id\). Since \(Z_{\Phi^{-k}\sigma}=Z_\sigma\),
    in the rational case with \(S=\Sigma_0\) we obtain
    \[
        \rho R_k(\sigma)=Z_\sigma|_{V^\vee}
        \qquad\text{ for }\sigma\in\Sigma_k.\qedhere
    \]
\end{pf}

\begin{cor}\label{cor:quotient}
    If \(\cA\) is rational, the component \(S\) of the linear section
    of codimension \(m-r\) in Theorem~\ref{thm:realization} can be
    realized as a component of \(\Stab_\Gamma(X)\) for a quotient
    lattice \(\Gamma\) of \(\Knum(X)\).
\end{cor}

\begin{pf}
    For \(m=0\) take \(\Gamma=\Knum(X)\). Otherwise choose rational
    defining forms and a rational point \(v\in M(\cA)\).
    By the choice of \(u^0\) and the fiber restrictions,
    \(Z_{\sigma_0}(S_l)\in i\QQ^\times\). Rescaling the forms over
    \(\QQ\), we may assume that \(\alpha_l(v)=Z_{\sigma_0}(S_l)/i\).
    Then \(G(\sigma_0)=\alpha(iv)\) lies in the rational subspace
    \(L=\alpha(\CC^r)\). Consider
    \[
        L^\perp=\left\{\sum_l a_l[S_l]\ \middle|\
                     \sum_l a_l z_l=0\text{ for every }z\in L\right\}.
    \]
    Set \(K=\Knum(X)\cap L^\perp\) and \(\Gamma=\Knum(X)/K\).
    Since \(L\) is rational, \(K\otimes\CC=L^\perp\). Moreover,
    \(\Gamma\) is torsion free since \(nu\in L^\perp\) implies
    \(u\in L^\perp\) for any nonzero integer \(n\). Thus
    \[
        G(\sigma)\in L
        \quad\Longleftrightarrow\quad Z_\sigma(K)=0
        \quad\Longleftrightarrow\quad Z_\sigma
               \text{ factors through }\Gamma.
    \]
    If \(q\colon\Knum(X)\to\Gamma\) is the quotient, then
    \(\|q(v)\|_{\mathrm{quot}}\leqslant\|v\|\). Thus the support
    property descends to \(\Gamma\).

    Conversely, let \(\tau\) lie in the component of \(\sigma_0\)
    in \(\Stab_\Gamma(X)\). By \cite[Proposition~8.1]{bridgeland2007stability},
    \(D=d_{\mathrm B}(\sigma_0,\tau)<\infty\). For every
    \(\tau\)-semistable \(E\), the \(\sigma_0\)-HN filtration gives
    \[
        \|[E]\|\leqslant C_0m_{\sigma_0}(E)
           \leqslant C_0e^Dm_\tau(E)=C_0e^D|Z_\tau(E)|.
    \]
    Thus \(\tau\) satisfies the support property on \(\Knum(X)\).
    Both identifications preserve phases and masses, hence also
    \(d_{\mathrm B}\). They therefore identify the two connected
    components.
\end{pf}

By Theorem~\ref{thm:integral}, a nonempty finite essential central arrangement is defined by
the exceptional classes of a projective small resolution if and only
if it is rational. For example, order the vertices of a finite graph
and take
\[
    v_{ij}=e_j-e_i\quad(i<j),\qquad
    \ell((a_i))=\sum_i i a_i,\qquad \ell(v_{ij})=j-i>0.
\]
Taking \(L\) to be the integral span of the edge vectors realizes
the corresponding essential graphic arrangement. In
Lemma~\ref{lem:cut}, \(B\) may be a product of three elliptic curves.

We next apply Theorem~\ref{thm:realization} to cycle arrangements.
For \(n\geqslant1\), write \(W_n=\bigvee_{\nu\in\mathbb N}S^n\).
For an oriented cycle with \(n+2\) edges, the successive differences
of the vertex coordinates give
\[
    \begin{aligned}
        U_{n+2}&=\{z\in(\CC^*)^{n+2}\mid z_1+\cdots+z_{n+2}=0\},\\
        \widehat U_{n+2}&=\{w\in\CC^{n+2}\mid
                             e^{w_1}+\cdots+e^{w_{n+2}}=0\}.
    \end{aligned}
\]
Fixing one vertex coordinate recovers all the others from the
differences. Thus \(U_{n+2}\) is the essential arrangement complement
and \(\widehat U_{n+2}\) is its universal abelian cover by
Lemma~\ref{lem:exp}. The same description applies after rescaling
whenever the forms satisfy a unique relation up to scalar with
all coefficients nonzero.

\begin{cor}\label{cor:exp-product}
    Let \(n_1,\ldots,n_s\geqslant1\), with \(s\geqslant1\).
    For every \(d\geqslant3\) and \(3\leqslant\kappa\leqslant d\),
    one can choose \(X\) and the components \(\Sigma_k\) of
    Theorem~\ref{thm:realization} with maps
    \[
        \prod_{l=1}^s\widehat U_{n_l+2}\xrightarrow{j_k}\Sigma_k
        \xrightarrow{R_k}\prod_{l=1}^s\widehat U_{n_l+2},
        \qquad R_kj_k=\id.
    \]
    The map \(R_k\) is a holomorphic submersion and \(j_k\) is
    continuous. Exponentiating the coordinates of \(R_k\) gives
    the central charges of the chosen classes with the signs
    determined by the orientations.
\end{cor}

\begin{pf}
    Apply the rational case of Theorem~\ref{thm:realization} to the product of
    the cycle arrangements. By Lemma~\ref{lem:exp}, the universal
    abelian cover of its complement is \(\prod_l\widehat U_{n_l+2}\),
    with covering map given by the coordinatewise exponential.
\end{pf}

Taking the cycles of lengths three and four together gives the following result. 
\begin{cor}\label{cor:all-degrees}
    For every \(d\geqslant3\) and \(3\leqslant\kappa\leqslant d\),
    there is a smooth projective complex \(d\)-fold \(X\) of Kodaira
    dimension \(\kappa\) whose stability manifold has infinitely many
    pairwise homeomorphic connected components \(\Sigma_j\) with
    \(\pi_k(\Sigma_j)\ne0\) for $j\in\ZZ$ and $k\geqslant1$. The homeomorphisms preserve the central charge, and exactly one
    of these components contains geometric stability conditions.

    Moreover, given a finite essential rational central arrangement
    \(\cA\), we may choose \(X\) and the \(\Sigma_j\) so that
    \(M(\cA)^{\ab}\) is a retract of each \(\Sigma_j\).
\end{cor}

\begin{pf}
    It suffices to prove the assertion with a given arrangement
    \(\cA\). We apply the rational case of Theorem~\ref{thm:realization}
    to the product of \(\cA\) with the two cycle arrangements. Since
    universal abelian covers preserve products, each \(\Sigma_j\)
    admits a retraction onto
    \(
        M(\cA)^{\ab}\times\widehat U_3\times\widehat U_4.
    \) Projection to the first factor gives the required retract.
    By Proposition~\ref{prop:cycle},
    the other two factors have the homotopy types of \(W_1\) and
    \(W_2\), respectively. In particular, the free group
    \(F_\infty=\pi_1(W_1)\) of countably infinite rank is a retract of
    \(\pi_1(\Sigma_j)\).

    To compute the contribution of \(W_2\), group its spheres in
    pairs and write \(W_2=\bigvee_{\nu\geqslant1}Y_\nu\), where
    \(Y_\nu=S^2\vee S^2\). For \(k\geqslant2\), the inclusions
    induce a split injection
    \(\bigoplus_\nu\pi_k(Y_\nu)\hookrightarrow\pi_k(W_2)\).
    Indeed, the projections onto the \(Y_\nu\) give a left inverse,
    since every map \(S^k\to W_2\) has image in a finite subcomplex.

    Let \(a,b\) be the two sphere inclusions in \(Y_\nu\).
    By \cite{hilton1955homotopy}, the Whitehead products
    \(a,\allowbreak [b,a],\allowbreak [[b,a],a],\ldots\) give direct summands
    \(\pi_k(S^q)\) of \(\pi_k(Y_\nu)\) for \(q=2,3,4,\ldots\),
    respectively. We thus obtain a split injection
    \begin{equation}\label{eq:hilton}
        \bigoplus_{q=2}^k\ \bigoplus_{\nu\geqslant1}\pi_k(S^q)
        \hookrightarrow\pi_k(W_2).
    \end{equation}
    Taking \(q=k\) gives a direct summand
    \(\bigoplus_{\mathbb N}\ZZ\) in \(\pi_k(\Sigma_j)\) for every
    \(k\geqslant2\). The remaining assertions follow from
    Theorem~\ref{thm:realization}.
\end{pf}

\begin{cor}\label{cor:torsion}
    For every finitely generated abelian group \(A\) there is an
    integer \(k_A\) such that \(A^{(\mathbb N)}\) is a direct
    summand of \(\pi_k(\Sigma_j)\) for all \(k\geqslant k_A\) and
    all components \(\Sigma_j\) constructed in the preceding proof.
\end{cor}

\begin{pf}
    We may assume \(A\ne0\). Write \(A=\bigoplus_{l=1}^s A_l\),
    where each \(A_l\) is infinite cyclic or cyclic of prime power
    order. For \(A_l=\ZZ\) set \(s_l=0\). Otherwise, by
    \cite[Lemma~3]{boyde2022hyperbolicity}, choose \(s_l\) such that
    \(A_l\) is a direct summand of the stable homotopy group
    \(\pi_{s_l}^{\mathrm S}\).

    Set \(k_A=2+2\max_l s_l\). For \(k\geqslant k_A\), set
    \(q_l=k-s_l\). Since \(q_l\geqslant s_l+2\), the suspension
    maps are isomorphisms in these degrees, so
    \[
        \pi_k(S^{q_l})=\pi_{q_l+s_l}(S^{q_l})
          \simeq\pi_{s_l}^{\mathrm S}\simeq A_l\oplus B_l
    \]
    for some abelian group \(B_l\). Partition \(\mathbb N\) into
    disjoint infinite subsets \(I_1,\ldots,I_s\). Taking \(q=q_l\)
    for \(\nu\in I_l\) in \eqref{eq:hilton} gives
    \(\bigoplus_l\bigoplus_{\nu\in I_l}A_l\simeq A^{(\mathbb N)}\)
    as a direct summand of \(\pi_k(W_2)\), hence also of
    \(\pi_k(\Sigma_j)\).
\end{pf}

\appendix
\section{Arrangement complements and their homotopy groups}\label{app:topology}
In this appendix, we compute the homotopy types of the universal
abelian covers used in Section~\ref{sec:linear}. In addition, we also consider
generic central arrangements and give some further applications
of Theorem~\ref{thm:realization}.

\begin{prop}\label{prop:cycle}
    For \(n\geqslant1\) there are homotopy equivalences
    \[
        \widehat U_{n+2}\simeq\RR^{n+1}\setminus\ZZ^{n+1}\simeq W_n .
    \]
    We have \(\pi_1(W_1)=F_\infty\). For \(n\geqslant2\), \(W_n\) is \((n-1)\)-connected and \(\pi_n(W_n)\cong\bigoplus_{\ZZ^{n+1}}\ZZ\).
\end{prop}

\begin{pf}
    Set \(S(v)=\sum_{j=1}^{n+1}e^{v_j}\). Taking
    \(v_j=w_j-w_{n+2}+i\pi\) for \(1\leqslant j\leqslant n+1\)
    identifies \(\widehat U_{n+2}\) with \(\CC\times S^{-1}(1)\),
    where \(w_{n+2}\) is the free coordinate. On the half-plane
    \(\mathbb H_+=\{z\in\CC\mid\Re z>0\}\), choose the logarithm
    with \(\log 1=0\). Then
    \[
        \begin{aligned}
            S^{-1}(1)\times\mathbb H_+&\xrightarrow{\ \sim\ }
               \{v\in\CC^{n+1}\mid\Re S(v)>0\},\\
            (v,z)&\longmapsto(v_j+\log z)_j
        \end{aligned}
    \]
    is a homeomorphism with inverse
    \(v\mapsto((v_j-\log S(v))_j,S(v))\). Both \(\CC\) and
    \(\mathbb H_+\) are contractible. Write \(v_j=\log r_j+iy_j\). Projection to \(y\) gives
    \[
        \left\{(r,y)\in\RR_{>0}^{n+1}\times\RR^{n+1}
              \ \middle|\ \sum_j r_j\cos y_j>0\right\}
        \to B=\{y\mid\max_j\cos y_j>0\}.
    \]
   Note that the fibers are convex. For \(a_j=\max\{\cos y_j,0\}\), set
    \[
        r_j(y)=1+\frac{(n+2)a_j}{\sum_l a_l^2},\qquad
        \sum_jr_j(y)\cos y_j=\sum_j\cos y_j+n+2\geqslant1.
    \]
    Thus \((r,y)\mapsto((1-s)r+sr(y),y)\), \(0\leqslant s\leqslant1\),
    gives a deformation retraction onto the image of this section.

    For \(a\in\ZZ^{n+1}\), let \(c_a\) be the center of the cube
    \(Q_a=2\pi a+[0,2\pi]^{n+1}\). In this cube, a point \(y\)
    belongs to \(B\) precisely when \(r=\|y-c_a\|_\infty>\pi/2\).
    The homeomorphism
    \[
        Q_a\setminus\{c_a\}\to B\cap Q_a,\qquad
        y\longmapsto c_a+\frac{\pi+r}{2r}(y-c_a)
    \]
    fixes \(\partial Q_a\). These maps agree on common faces.
    Translation and rescaling give
    \(B\cong\RR^{n+1}\setminus\ZZ^{n+1}\).

    Center unit cubes at the lattice points. Radial projection
    in each punctured cube gives a deformation retraction onto the
    cubical \(n\)-skeleton \(K_n\). The augmented cellular chain
    complex of \(\RR^{n+1}\) is exact, so
    \[
        H_n(K_n,\ZZ)=\ker\partial_n=\operatorname{im}\partial_{n+1}
             \simeq C_{n+1}(\RR^{n+1},\ZZ)
             \simeq\bigoplus_{\ZZ^{n+1}}\ZZ.
    \]
    For \(n=1\), collapsing a maximal tree gives \(K_1\simeq W_1\).
    For \(n\geqslant2\), every map \(S^j\to K_n\), \(j<n\),
    extends to \(D^{j+1}\to\RR^{n+1}\). By cellular approximation
    relative to the boundary, the extension can be taken in \(K_n\).
    Thus \(K_n\) is \((n-1)\)-connected. The boundaries of the
    \((n+1)\)-cubes represent the displayed basis. Joining their
    base points to a common point gives a map
    \(\bigvee_{a\in\ZZ^{n+1}}S^n\to K_n\) inducing an isomorphism
    on integral homology. Since both spaces are simply connected
    CW complexes, this is a homotopy equivalence. In particular,
    \(\pi_n(W_n)\simeq H_n(W_n,\ZZ)\) for \(n\geqslant2\).
\end{pf}

\begin{prop}\label{prop:generic}
    If \(\cA\) consists of \(m>r\geqslant2\) central hyperplanes
    in general position in \(\CC^r\), then
    \(M(\cA)^{\ab}\simeq W_{r-1}\).
\end{prop}

\begin{pf}
    Set \(q=r-1\) and \(M'=M(\cA)\cap\{\alpha_m=1\}\).
    The map \(z\mapsto(\alpha_m(z),z/\alpha_m(z))\) identifies
    \(M(\cA)\) with \(\CC^*\times M'\). Here \(M'\) is the
    complement of \(m-1\) affine hyperplanes in general position
    in \(\CC^q\). By \cite{hattori1975topology}, it has the
    homotopy type of the \(q\)-skeleton of \(T^{m-1}\) with its
    product cell structure. The inclusion of this skeleton induces
    an isomorphism on \(H_1\), even for \(q=1\), since the cellular
    differentials of the torus vanish. Pulling back the universal
    cover of the torus, we obtain
    \[
        M(\cA)^{\ab}\simeq\CC\times(M')^{\ab}
           \simeq K\coloneq(\RR^{m-1})^{(q)}.
    \]
    As in Proposition~\ref{prop:cycle}, \(K\) is \((q-1)\)-connected.
    Its top homology \(H_q(K,\ZZ)=\ker\partial_q\) is a subgroup
    of the cellular \(q\)-chains, hence is free of at most
    countable rank. Since \(q+1\leqslant m-1\),
    the boundaries of infinitely many pairwise disjoint
    \((q+1)\)-cubes give independent classes. Hence
    \(H_q(K,\ZZ)\simeq\bigoplus_{\mathbb N}\ZZ\).
    For \(q=1\), we collapse a maximal tree. For \(q\geqslant2\), we
    represent a basis by spheres using \(\pi_q(K)\simeq H_q(K,\ZZ)\).
    The resulting homology equivalence \(W_q\to K\) is a homotopy
    equivalence as above.
\end{pf}

For the components \(\Sigma_k\) of Corollary~\ref{cor:exp-product},
Proposition~\ref{prop:cycle} shows that \(\prod_lW_{n_l}\) is a
homotopy retract of \(\Sigma_k\). Retaining one sphere in each
factor gives maps
\[
    \prod_l S^{n_l}\xrightarrow{j}\Sigma_k
    \xrightarrow{R}\prod_l S^{n_l},\qquad Rj\simeq\id.
\]
For generators \(u_l\in H^{n_l}(S^{n_l},\ZZ)\), we obtain
\[
    R^*\left(\prod_l\operatorname{pr}_l^*u_l\right)\ne0
    \quad\text{in }H^{\sum_l n_l}(\Sigma_k,\ZZ).
\]

A lattice isotopy induces a diffeomorphism of complements
\cite{randell1989lattice}. It lifts to their abelian covers since
the commutator subgroup is characteristic. For generic central
arrangements of \(m>r\geqslant2\) hyperplanes, the space of ordered
defining forms is the connected Zariski open set
\[
    \left\{(\alpha_1,\ldots,\alpha_m)\ \middle|\
        \det(\alpha_{i_1},\ldots,\alpha_{i_r})\ne0
        \text{ for all }i_1<\cdots<i_r\right\}.
\]
It contains rational points, for instance
\(\alpha_j=(1,j,\ldots,j^{r-1})\). A piecewise smooth path to such
a point preserves the intersection lattice. Hence the abelian cover
is homeomorphic to a retract of a component for a rational generic
arrangement of the same rank and size. By Propositions~\ref{prop:generic}
and~\ref{prop:cycle}, it is also a homotopy retract of a component
for the cycle of length \(r+1\). For \(m\geqslant r+2\) the generic
matroid has a \(U_{2,4}\) minor and is not graphic.

For an essential rational affine arrangement with complement \(M\),
homogenizing its defining forms and adjoining the hyperplane at
infinity gives a central arrangement with complement
\(\CC^*\times M\) and universal abelian cover \(\CC\times M^{\ab}\).
For example, four lines of slopes \(0,1,\infty,t\) are projectively
equivalent to a rational arrangement precisely when
\(t\in\QQ\setminus\{0,1\}\), by the six possible cross-ratios.
For all \(t\ne0,1\) their complements have the same topological type.
The ordinary complement of a pencil of \(m\geqslant2\) lines has
homotopy type \(S^1\times\bigvee^{m-1}S^1\). Both factors are
retracts of \(W_1\). Thus a product of triangle arrangements realizes
the ordinary complement of any finite product of such pencils as a
homotopy retract of a single stability component.

For a parallel connection along a marked hyperplane in each of two
arrangements, let \(D_i\) be the section of the \(i\)-th complement
where the marked defining form is one. Equating the two values
gives a complement \(\CC^*\times D_1\times D_2\). Its universal
abelian cover is homotopy equivalent to the product of the two
original covers. The same argument applies to iterated parallel
connections.

\raggedbottom
\bibliographystyle{alpha}
\bibliography{Hyperplane_arrangements_references}

\newcommand{\etalchar}[1]{$^{#1}$}
\begin{thebibliography}{CHQY26b}

\bibitem[Bay19]{bayer2019short}
A.~Bayer.
\newblock A short proof of the deformation property of {Bridgeland} stability conditions.
\newblock {\em Mathematische Annalen}, 375:1597--1613, 2019.

\bibitem[BB17]{bayer2017derived}
A.~Bayer and Tom Bridgeland.
\newblock Derived automorphism groups of {K3} surfaces of {Picard} rank 1.
\newblock {\em Duke Mathematical Journal}, 166(1):75--124, 2017.

\bibitem[BB20]{bodzenta2020categorifying}
Agnieszka Bodzenta and Alexey Bondal.
\newblock Categorifying non-commutative deformations.
\newblock {\em arXiv preprint \href{https://arxiv.org/abs/2004.03084}{arXiv:2004.03084}}, 2020.

\bibitem[BN16]{brevik2016grothendieck}
J.~Brevik and S.~Nollet.
\newblock {Grothendieck--Lefschetz} theorem with base locus.
\newblock {\em Israel Journal of Mathematics}, 212:107--122, 2016.

\bibitem[Boy22]{boyde2022hyperbolicity}
G.~Boyde.
\newblock {$p$}-hyperbolicity of homotopy groups via {$K$}-theory.
\newblock {\em Mathematische Zeitschrift}, 301:977--1009, 2022.

\bibitem[BPP16]{broomhead2016discrete}
Nathan Broomhead, David Pauksztello, and David Ploog.
\newblock Discrete derived categories {II}: the silting pairs {CW} complex and the stability manifold.
\newblock {\em Journal of the London Mathematical Society (2)}, 93(2):273--300, 2016.

\bibitem[BPPW22]{broomhead2022partial}
Nathan Broomhead, David Pauksztello, David Ploog, and Jon Woolf.
\newblock Partial compactification of stability manifolds via massless semistable objects.
\newblock {\em arXiv preprint \href{https://arxiv.org/abs/2208.03173v2}{arXiv:2208.03173v2}}, 2022.

\bibitem[Bri07]{bridgeland2007stability}
Tom Bridgeland.
\newblock Stability conditions on triangulated categories.
\newblock {\em Annals of Mathematics (2)}, 166(2):317--345, 2007.

\bibitem[Bri08]{bridgeland2008stability}
Tom Bridgeland.
\newblock Stability conditions on {K3} surfaces.
\newblock {\em Duke Mathematical Journal}, 141(2):241--291, 2008.

\bibitem[Che25]{cheng2025bridgeland}
Yiran Cheng.
\newblock {Bridgeland} stability conditions on some higher-dimensional {Calabi--Yau} manifolds and generalized {Kummer} varieties.
\newblock {\em arXiv preprint \href{https://arxiv.org/abs/2510.22432}{arXiv:2510.22432}}, 2025.

\bibitem[Che26]{cheng2026remark}
Yiran Cheng.
\newblock A remark on the full support property.
\newblock {\em arXiv preprint \href{https://arxiv.org/abs/2608.14540}{arXiv:2608.14540}}, 2026.

\bibitem[Cho26]{chou2026stability}
Tzu-Yang Chou.
\newblock Stability manifolds and resolutions of singularities.
\newblock {\em arXiv preprint \href{https://arxiv.org/abs/2611.21297}{arXiv:2611.21297}}, 2026.

\bibitem[CHQY26a]{chen2026smith}
D.~Chen, J.~Huang, Y.~Qiu, and F.~Yu.
\newblock Non-asphericity of strata of {Abelian} differentials: fundamental groups and {Smith} theory.
\newblock {\em arXiv preprint \href{https://arxiv.org/abs/2612.02401}{arXiv:2612.02401}}, 2026.

\bibitem[CHQY26b]{chen2026non}
D.~Chen, J.~Huang, Y.~Qiu, and F.~Yu.
\newblock Non-asphericity of strata of genus-one differentials and stability spaces.
\newblock {\em arXiv preprint \href{https://arxiv.org/abs/2606.24135}{arXiv:2606.24135}}, 2026.

\bibitem[dCM02]{decataldo2002hard}
M.~A.~A. de~Cataldo and L.~Migliorini.
\newblock The hard {Lefschetz} theorem and the topology of semismall maps.
\newblock {\em Annales Scientifiques de l'{\'E}cole Normale Sup{\'e}rieure (4)}, 35(5):759--772, 2002.

\bibitem[FLZ22]{fu2022stability}
L.~Fu, Chunyi Li, and Xiaolei Zhao.
\newblock Stability manifolds of varieties with finite {Albanese} morphisms.
\newblock {\em Transactions of the American Mathematical Society}, 375(8):5669--5690, 2022.

\bibitem[Hat75]{hattori1975topology}
A.~Hattori.
\newblock Topology of {$\mathbb{C}^n$} minus a finite number of affine hyperplanes in general position.
\newblock {\em Journal of the Faculty of Science, University of Tokyo, Section IA, Mathematics}, 22(2):205--219, 1975.

\bibitem[Hil55]{hilton1955homotopy}
P.~J. Hilton.
\newblock On the homotopy groups of the union of spheres.
\newblock {\em Journal of the London Mathematical Society}, 30:154--172, 1955.

\bibitem[HS24]{haiden2024stability}
F.~Haiden and B.~Sung.
\newblock The stability manifold of {$E\times E\times E$}.
\newblock {\em arXiv preprint \href{https://arxiv.org/abs/2410.08028}{arXiv:2410.08028}}, 2024.

\bibitem[IQ23]{ikeda2023stability}
A.~Ikeda and Y.~Qiu.
\newblock {$q$}-stability conditions on {Calabi--Yau}-{$\mathbb{X}$} categories.
\newblock {\em Compositio Mathematica}, 159(7):1347--1386, 2023.

\bibitem[Jan92]{jannsen1992motives}
U.~Jannsen.
\newblock Motives, numerical equivalence, and semi-simplicity.
\newblock {\em Inventiones Mathematicae}, 107:447--452, 1992.

\bibitem[KYZ09]{keller2008hall}
Bernhard Keller, Dong Yang, and Guodong Zhou.
\newblock The hall algebra of a spherical object.
\newblock {\em Journal of the London Mathematical Society (2)}, 80(3):771--784, 2009.
\newblock \href{https://arxiv.org/abs/0810.5546}{arXiv:0810.5546}.

\bibitem[Li17]{li2017space}
Chunyi Li.
\newblock The space of stability conditions on the projective plane.
\newblock {\em Selecta Mathematica (N.S.)}, 23(4):2927--2945, 2017.

\bibitem[Li26]{li2026remark}
Chunyi Li.
\newblock A remark on stability conditions on smooth projective varieties.
\newblock {\em arXiv preprint \href{https://arxiv.org/abs/2601.22994}{arXiv:2601.22994}}, 2026.

\bibitem[Liu21]{liu2021stability}
Y.~Liu.
\newblock Stability conditions on product varieties.
\newblock {\em Journal f{\"u}r die reine und angewandte Mathematik}, 770:135--157, 2021.

\bibitem[LLL{\etalchar{+}}26]{li2026stability}
Chunyi Li, Zhiyu Liu, Ziqi Liu, Emanuele Macr{\`\i}, Alexander Perry, Paolo Stellari, and Xiaolei Zhao.
\newblock Stability conditions and moduli spaces on projective families.
\newblock {\em arXiv preprint \href{https://arxiv.org/abs/2607.28411}{arXiv:2607.28411}}, 2026.

\bibitem[LMP{\etalchar{+}}26]{li2026products}
Chunyi Li, Emanuele Macr{\`\i}, Alexander Perry, Paolo Stellari, and Xiaolei Zhao.
\newblock Stability conditions on products of curves and {Hilbert} schemes of surfaces.
\newblock {\em Geometry \& Topology}, 30:3485--3512, 2026.

\bibitem[Mac07]{macri2007stability}
Emanuele Macr{\`\i}.
\newblock Stability conditions on curves.
\newblock {\em Mathematical Research Letters}, 14(4):657--672, 2007.

\bibitem[Nee24]{neeman2024bounded}
Amnon Neeman.
\newblock Bounded {$t$}-structures on the category of perfect complexes.
\newblock {\em Acta Mathematica}, 233(2):239--284, 2024.

\bibitem[Nor26]{nordskova2026disconnected}
A.~Nordskova.
\newblock Disconnected {$\operatorname{Stab}(X)$} and infinitely many braid group orbits.
\newblock {\em arXiv preprint \href{https://arxiv.org/abs/2607.25391}{arXiv:2607.25391}}, 2026.

\bibitem[Oka06]{okada2006stability}
S.~Okada.
\newblock Stability manifold of {$\mathbb{P}^1$}.
\newblock {\em Journal of Algebraic Geometry}, 15(3):487--492, 2006.

\bibitem[Orl09]{orlov2009remarks}
Dmitri Orlov.
\newblock Remarks on generators and dimensions of triangulated categories.
\newblock {\em Moscow Mathematical Journal}, 9(1):143--149, 2009.

\bibitem[OT92]{orlik1992arrangements}
P.~Orlik and H.~Terao.
\newblock {\em Arrangements of hyperplanes}, volume 300 of {\em Grundlehren der mathematischen Wissenschaften}.
\newblock Springer-Verlag, Berlin, 1992.

\bibitem[OY26]{ouchi2026disconnectedness}
G.~Ouchi and T.~Yoshida.
\newblock Disconnectedness of stability manifolds and their geometric loci, and separation of braid orbits of semiorthogonal decompositions.
\newblock {\em arXiv preprint \href{https://arxiv.org/abs/2610.41344}{arXiv:2610.41344}}, 2026.

\bibitem[PSZ18]{pauksztello2018contractibility}
David Pauksztello, M.~Saor{\'i}n, and A.~Zvonareva.
\newblock Contractibility of the stability manifold for silting-discrete algebras.
\newblock {\em Forum Mathematicum}, 30(5):1255--1263, 2018.

\bibitem[QW18]{qiu2018contractible}
Y.~Qiu and Jon Woolf.
\newblock Contractible stability spaces and faithful braid group actions.
\newblock {\em Geometry \& Topology}, 22(6):3701--3760, 2018.

\bibitem[Ran89]{randell1989lattice}
R.~Randell.
\newblock Lattice-isotopic arrangements are topologically isomorphic.
\newblock {\em Proceedings of the American Mathematical Society}, 107(2):555--559, 1989.

\bibitem[Rek24]{rekuski2024contractibility}
N.~Rekuski.
\newblock Contractibility of the geometric stability manifold of a surface.
\newblock {\em arXiv preprint \href{https://arxiv.org/abs/2310.10499v2}{arXiv:2310.10499v2}}, 2024.

\bibitem[Sch94]{scholl1994classical}
A.~J. Scholl.
\newblock Classical motives.
\newblock In {\em Motives}, volume~55 of {\em Proceedings of Symposia in Pure Mathematics}, pages 163--187. American Mathematical Society, Providence, RI, 1994.
\newblock Part 1.

\bibitem[ST01]{seidel2001braid}
P.~Seidel and R.~Thomas.
\newblock Braid group actions on derived categories of coherent sheaves.
\newblock {\em Duke Mathematical Journal}, 108(1):37--108, 2001.

\bibitem[Suc14]{suciu2014hyperplane}
A.~I. Suciu.
\newblock Hyperplane arrangements and {Milnor} fibrations.
\newblock {\em Annales de la Facult{\'e} des Sciences de Toulouse. Math{\'e}matiques (6)}, 23(2):417--481, 2014.

\bibitem[{The}26]{stacks-project}
{The Stacks Project Authors}.
\newblock {Stacks Project}.
\newblock \url{https://stacks.math.columbia.edu}, 2026.

\bibitem[Tod08]{toda2008stability}
Y.~Toda.
\newblock Stability conditions and crepant small resolutions.
\newblock {\em Transactions of the American Mathematical Society}, 360(11):6149--6178, 2008.

\bibitem[Tod09]{toda2009stability}
Y.~Toda.
\newblock Stability conditions and {Calabi--Yau} fibrations.
\newblock {\em Journal of Algebraic Geometry}, 18(1):101--133, 2009.
\newblock \href{https://arxiv.org/abs/math/0608495}{arXiv:math/0608495}.

\bibitem[Zar00]{zarhin2000hyperelliptic}
Y.~G. Zarhin.
\newblock Hyperelliptic {Jacobians} without complex multiplication.
\newblock {\em Mathematical Research Letters}, 7:123--132, 2000.

\bibitem[Bon18]{bondal2018perverse}
A.~Bondal, M.~Kapranov, and V.~Schechtman,
\emph{Perverse schobers and birational geometry},
Selecta Math. (N.S.) \textbf{24} (2018), no.~1, 85--143.
\href{https://arxiv.org/abs/1801.08286}{arXiv:1801.08286}.

\end{thebibliography}

\end{document}